\documentclass[11pt,a4paper]{amsart}
\usepackage[T1]{fontenc}
\usepackage{lmodern}
\usepackage{amsmath,amssymb,mathtools}
\usepackage[margin=30mm]{geometry}
\usepackage[hidelinks]{hyperref}
\usepackage{microtype}
\usepackage{booktabs}
\usepackage{graphicx}
\allowdisplaybreaks[2]
\newtheorem{theorem}{Theorem}[section]
\newtheorem{lemma}[theorem]{Lemma}
\newtheorem{proposition}[theorem]{Proposition}
\newtheorem{corollary}[theorem]{Corollary}
\theoremstyle{remark}
\newtheorem{remark}[theorem]{Remark}
\newcommand{\F}{\mathbb F}
\newcommand{\Gm}{\mathbb G_m}
\newcommand{\T}{\mathbb T}
\newcommand{\E}{\mathbb E}
\newcommand{\C}{\mathbb C}
\newcommand{\Z}{\mathbb Z}
\newcommand{\tr}{\operatorname{Tr}}
\newcommand{\rank}{\operatorname{rank}}
\newcommand{\Swan}{\operatorname{Swan}}
\newcommand{\Frob}{\operatorname{Frob}}
\newcommand{\PSL}{\operatorname{PSL}}
\newcommand{\e}{\mathrm e}
\newcommand{\abs}[1]{\left|#1\right|}
\newcommand{\norm}[1]{\left\|#1\right\|}
\title[Square-root bounds for binary sequences]{A square-root bound for the peak sidelobe level of binary sequences}
\author{Yuuki Kasugai\\\small Independent researcher, Japan}
\email{y.k3692academic@gmail.com}
\subjclass[2020]{11T24, 94A55, 11L05}
\keywords{Binary sequences, Peak sidelobe level, Aperiodic autocorrelation, Maximal-length sequences, Gauss sums, Legendre sequences, Extreme-value limits}
\begin{document}
\pagestyle{plain}

\begin{abstract}
Let $b(n)$ denote the minimum peak sidelobe level (PSL) among binary sequences of length $n$. We prove that $b(n)=O(\sqrt n)$, with $\limsup_{n\to\infty}b(n)/\sqrt n\le(1+2^{-144})^{-1/2}<1$ and corresponding limsup at most $1/\sqrt2$ along lengths $2^m-1$. Using a twisted fourth-moment estimate for Gauss sums, we obtain a uniform square-root bound for cyclic interval sums of suitable maximal-length sequences. We establish a functional limit theorem for these sums, prove Schmidt's Conjecture 3.4.9 with convergence of all fixed positive moments, and characterize the extremal limits of structured sequence families. Every rotation of a full-length Legendre sequence of odd prime length $p$ has PSL $\Omega(\sqrt p\log\log p)$. For independent random binary sequences, we obtain a joint limit law for the squared PSL divided by $2n$ and suitably centered, and the maximizing lag scaled by $(\log n)/n$: a Gumbel variable and an independent mean-one exponential variable, respectively.
\end{abstract}
\maketitle
\thispagestyle{plain}

\section{Introduction}
For a binary sequence $a=(a_0,\ldots,a_{n-1})\in\{-1,1\}^n$, define its aperiodic autocorrelations by
\begin{equation}\label{eq:autocorr}
 C_a(h)=\sum_{i=0}^{n-h-1}a_i a_{i+h},\qquad 1\le h<n.
\end{equation}
The peak sidelobe level is $\PSL(a)=\max_{1\le h<n}|C_a(h)|$, and the associated extremal quantity is
\[
 b(n)=\min_{a\in\{-1,1\}^n}\PSL(a).
\]
A classical problem in sequence design is to minimize the magnitudes of the nontrivial aperiodic autocorrelations. Following early work of Moon and Moser~\cite{MoonMoser}, Alon, Litsyn, and Shpunt~\cite{ALS} established the typical order $\sqrt{n\log n}$ for random binary sequences. Schmidt~\cite{Schmidt} proved that the peak sidelobe level divided by $\sqrt{n\log n}$ converges in probability to $\sqrt2$. For the existence problem, Schmidt~\cite{SchmidtConstruction} gave a deterministic construction with $b(n)\le\sqrt{2n\log(2n)}$ for every $n>1$, and Mercer~\cite{Mercer} proved the upper bound $b(n)\le\sqrt{2n(\log n-\log\log n+0.862)}$. For maximal-length shift-register sequences (or $m$-sequences), Sarwate~\cite{Sarwate} proved an $O(\sqrt N\log N)$ upper bound for every Galois sequence of length $N=2^m-1$, whereas the merit-factor argument gives a lower bound of order $\sqrt N$ for every such sequence; see also~\cite[Theorems 3.4.6 and 3.4.7]{SchmidtSurvey}. The results and numerical investigations of Jedwab and Yoshida~\cite{JY} and Dmitriev and Jedwab~\cite{DJ} motivate the question of whether the square-root scale can be attained in this family.

G\"unther~\cite[Section 5.6, p.~140]{Gunther} lists as open problems the existence of binary sequence families with peak sidelobe level $o(\sqrt{n\log n})$ and of Galois sequence families with peak sidelobe level $O(\sqrt n)$. Jedwab and Yoshida~\cite[Section 7, question (ii)]{JY} also asked whether some or all maximal-length sequences have PSL of square-root order. Theorems~\ref{thm:main} and~\ref{thm:interval} answer these existence questions.
\subsection{Square-root bounds and maximal-length sequences}
\begin{theorem}\label{thm:main}
There is an absolute constant $K>0$ such that, for every integer $n\ge2$, there exists $a\in\{-1,1\}^n$ satisfying
\begin{equation}\label{eq:main}
 \PSL(a)\le K\sqrt n.
\end{equation}
Moreover,
\begin{equation}\label{eq:asymptotic}
 \limsup_{n\to\infty}\frac{b(n)}{\sqrt n}\le(1+2^{-144})^{-1/2}<1,
\qquad
\limsup_{m\to\infty}\frac{b(2^m-1)}{\sqrt{2^m-1}}\le\frac1{\sqrt2}.
\end{equation}
\end{theorem}
The square-root bound follows from a uniform estimate for cyclic interval sums of maximal-length sequences. Its main arithmetic input is a twisted fourth-moment estimate for Gauss sums with an error linear in the band size, together with the short-sum bound of Bourgain and Chang~\cite{BC}. The sharper constants in~\eqref{eq:asymptotic} follow from the limit law and sign modulation.

For the maximal-length sequences, let $q=2^m$, $N=q-1$, and write
\[
 \psi(x)=(-1)^{\tr_{\F_q/\F_2}(x)}
\]
for the canonical nontrivial additive character of $\F_q$. Write $\T=\mathbb R/\Z$ with normalized Lebesgue measure. The Galois sequences of length $N$ are $(\psi(g^{s+i}))_{0\le i<N}$, where $g\in\F_q^\times$ is primitive and $s\in\Z/N\Z$. Powers of $g$ are indexed modulo $N$.
\begin{theorem}\label{thm:interval}
There is an absolute constant $C>0$ such that, for every sufficiently large power $q$ of $2$, some primitive element $g\in\F_q^\times$ satisfies
\begin{equation}\label{eq:interval}
 \max_{\substack{s\in\Z/N\Z\\0\le L\le N,\ L\in\Z}}
 \left|\sum_{j=0}^{L-1}\psi(g^{s+j})\right|\le C\sqrt q.
\end{equation}
\end{theorem}
For a primitive element $g$, define
\begin{equation}\label{eq:Aq}
 A_q(g)=q^{-1/2}\max_{\substack{s\in\Z/N\Z\\0\le L\le N,\ L\in\Z}}\abs{\sum_{j=0}^{L-1}\psi(g^{s+j})}.
\end{equation}
For $N>1$, the maximum PSL over cyclic shifts of a full-length maximal-length sequence equals $\sqrt q\,A_q(g)$ by~\eqref{eq:shift}, since the full-period sum and every one-term sum have modulus one. Motivated by numerical work of Dmitriev and Jedwab~\cite{DJ}, Schmidt~\cite[Conjecture 3.4.9]{SchmidtSurvey} conjectured convergence of the normalized expectation (see also~\cite[Conjecture 5.1.2]{Gunther}). Corollary~\ref{cor:schmidt} identifies the limit; Proposition~\ref{prop:all-moments} gives convergence of all fixed positive moments and polynomial tail bounds of arbitrarily high fixed order.
Write $o(k)$ for the odd part of a positive integer $k$.
\begin{theorem}[Limit law]\label{thm:limit}
When $g$ is chosen uniformly among the primitive elements of $\F_q^\times$, $A_q(g)$ converges in distribution, as $q=2^m\to\infty$, to $\operatorname{osc} F=\max F-\min F$, where
\[
 F(x)=\frac1\pi\sum_{k\ge1}\frac{\operatorname{Im}(Z_{o(k)}\e^{2\pi ikx})}{k}.
\]
The phases $Z_u$, indexed by positive odd integers, are independent and uniform on the unit circle. The dyadic partial sums converge uniformly almost surely on $\T$. In fact the centered, normalized cumulative-sum processes defined below converge in distribution to $F$ in $C(\T)$.
\end{theorem}
For a real measurable function $f$, let $\mathcal O(f)=\operatorname{ess\,sup} f-\operatorname{ess\,inf}f$. For $0<\alpha\le1$ put
\[
 V_\alpha(f)=\operatorname*{ess\,sup}_{x\in\T,\,0<t<\alpha}|f(x+t)-f(x)|,
 \qquad \kappa_\alpha=\operatorname{ess\,inf}V_\alpha(F),\qquad
 \kappa=\kappa_1.
\]
Here the last two essential infima are with respect to the law of $F$. For continuous functions we use the equivalent ordinary maximum over $0\le t\le\alpha$. Define
\[
 M_q(n)=\min_{g\ \mathrm{primitive},\ s\bmod N}
 \PSL\bigl((\psi(g^{s+i}))_{0\le i<n}\bigr),\qquad 2\le n\le N.
\]
\begin{theorem}[Endpoints and truncations]\label{thm:endpoints}
As $q=2^m\to\infty$,
\[
 \min_{g\ \mathrm{primitive}}A_q(g)\longrightarrow\kappa,
 \qquad \frac1{\sqrt2}<\kappa<0.810883.
\]
For every fixed $\alpha\in(0,1]$ and every integer sequence $n\le N$ with $n/N\to\alpha$,
\[
 M_q(n)/\sqrt q\longrightarrow\kappa_\alpha.
\]
Moreover, $\kappa_\alpha=\kappa$ for $\alpha\ge1/2$, $\kappa_\alpha^2\ge\alpha-3\alpha^2/4$ for $0<\alpha\le1/2$, and
\[
 \lim_{\alpha\downarrow0}\frac{\kappa_\alpha}{\sqrt\alpha}=1.
\]
For each $\varepsilon>0$, there is a constant $c_\varepsilon>0$ such that, for all sufficiently large $q$, at least a proportion $c_\varepsilon$ of the primitive elements satisfy $A_q(g)<\kappa+\varepsilon$.
\end{theorem}
\subsection{A barrier for Legendre sequences}
In contrast to maximal-length sequences, full-length Legendre sequences cannot attain the square-root scale, even after optimizing the cyclic shift. The classical correlation estimates of Mauduit and S\'ark\"ozy~\cite{MS1997} give the scale $O(\sqrt p\log p)$ for the PSL of every rotation (see also~\cite[Theorem~3.4.5]{SchmidtSurvey}). Jedwab and Yoshida~\cite[Proposition 3.1 and Section 7, question (i)]{JY} obtained a square-root lower bound from the merit factor and asked whether the minimum PSL over cyclic shifts is $\Theta(\sqrt{p\log p})$.
\begin{theorem}[Legendre sequences]\label{thm:legendre}
Let $p$ be an odd prime, let $\chi$ be the quadratic character of $\F_p$ with $\chi(0)=0$, and form a binary sequence by replacing the zero entry by either sign. For each $r\in\F_p$, let $s_r$ be its full-length cyclic shift starting at $r$. There is an absolute constant $c>0$ such that, for all sufficiently large $p$,
\[
 \min_{r\in\F_p}\PSL(s_r)\ge c\sqrt p\log\log p.
\]
\end{theorem}
For related results on maxima of partial sums of trace functions, see Bonolis~\cite{Bonolis2022} and Autissier, Bonolis, and Lamzouri~\cite{ABL2021}. Here the rotation is fixed while the lag determines both the Kloosterman parameter and the interval length.

\subsection{Extreme values for random sequences}
For independent random binary sequences we refine Schmidt's first-order asymptotic~\cite{Schmidt} by determining the joint limit law of the height and location of the maximum. The proof uses Koike's high-dimensional Gaussian approximation for quadratic forms~\cite{KoikeHD}.
\begin{theorem}[Random sequences]\label{thm:random-extremes}
Let $X_1,X_2,\ldots$ be independent uniform signs, put $C_h=\sum_{j=1}^{n-h}X_jX_{j+h}$, and define
\[
 M_n=\max_{1\le h<n}|C_h|,\qquad
 H_n=\min\{h:|C_h|=M_n\}.
\]
Set $a_n=\log n-\tfrac32\log\log n-\tfrac12\log\pi$. As $n\to\infty$,
\begin{equation}\label{eq:random-joint}
 \left(\frac{M_n^2}{2n}-a_n,\ \frac{(\log n)H_n}{n}\right)
 \Longrightarrow (G,E),
\end{equation}
where $G$ and $E$ are independent, $\Pr(G\le x)=\exp(-e^{-x})$ for $x\in\mathbb R$, and $\Pr(E>t)=e^{-t}$ for $t\ge0$. The same limit holds for any choice of maximizing lag in the case of ties.
\end{theorem}
Theorem~\ref{thm:random-general} in Section~\ref{sec:random-extremes} extends this result to independent centered unit-variance inputs with uniformly bounded exponential moments; the same section also treats sample-mean centering. Extreme-value limits for sample autocovariances are also studied by Xiao and Wu~\cite{XiaoWu2014}; here the range includes all nonzero lags of an independent sequence.

All implied constants are absolute except where dependence on a fixed parameter is specified. All logarithms are natural.

\section{Reduction to interval sums}\label{sec:reduction}
\begin{proof}[Proof of the square-root order bound from Theorem~\ref{thm:interval}]
Choose $q$ to be the smallest power of $2$ at least $n+1$, so that $n\le N$ and $q<2(n+1)$. Let $g$ be the primitive element given by Theorem~\ref{thm:interval}, and take $a_i=\psi(g^i)$ for $0\le i<n$.

For $1\le h<n\le N$, primitivity gives $1+g^h\ne0$, so there is an $s_h\in\Z/N\Z$ with $1+g^h=g^{s_h}$. The additivity of the trace in characteristic two gives
\begin{equation}\label{eq:shift}
 \psi(g^i)\psi(g^{i+h})=\psi((1+g^h)g^i)=\psi(g^{s_h+i}).
\end{equation}
Consequently
\[
 |C_a(h)|=\left|\sum_{i=0}^{n-h-1}\psi(g^{s_h+i})\right|
 \le C\sqrt q\le C\sqrt{2(n+1)}.
\]
The finitely many lengths for which $q$ is not sufficiently large are absorbed by increasing the absolute constant $K$.
\end{proof}

\section{Gauss-sum estimates and the uniform interval bound}\label{sec:gauss}
\subsection{A uniform twisted fourth moment}\label{sec:fourth}
Let $X=\widehat{\F_q^\times}$ be the group of complex multiplicative characters, including the trivial character. For $\rho\in X$ and a positive integer $j$, put
\[
 G(\rho)=\sum_{x\in\F_q^\times}\psi(x)\rho(x),\qquad
 U_j(\chi)=q^{-1/2}G(\chi^j).
\]
The standard Gauss sum identity gives $|U_j(\chi)|\le1$, including when $\chi^j$ is trivial.

\begin{lemma}[Uniform fourth moment]\label{lem:fourth}
Let $H\ge1$ be an integer and let $a,b,c,d\in[H,2H)\cap\Z$ with $\{a,b\}\ne\{c,d\}$ as multisets. Then for every $t\in\F_q^\times$,
\begin{equation}\label{eq:fourth}
 \left|\frac1N\sum_{\chi\in X}\chi(t)U_a(\chi)U_b(\chi)
 \overline{U_c(\chi)U_d(\chi)}\right|\le\frac{8H}{\sqrt q}.
\end{equation}
\end{lemma}
\begin{proof}
We use the geometric description of Gauss sums in Rojas-Le\'on~\cite[Sections 2--3, Lemma 1 and the proof of Proposition 2]{RL}. Write ${}^p\!\mathcal H^i$ for perverse cohomology and $\mathcal H^i$ for ordinary cohomology. Fix a prime $\ell\ne2$ and identify the relevant $\ell$-adic trace values with complex numbers. Let $\mathcal L_\psi$ denote the Artin--Schreier sheaf on $\Gm$ corresponding to $\psi$. For a positive integer $j$ set
\[
 [j](x)=x^j,\qquad V_j=[j]_*\mathcal L_\psi,\qquad \iota(x)=x^{-1}.
\]
If $j=2^s u$ with $u$ odd, the purely inseparable part of the power map does not alter the geometric covering degree $u$. Thus $V_j$ is lisse on $\Gm$ of rank $u$. Since the power map is finite,
\begin{equation}\label{eq:eulerV}
 \chi_c(V_j)=\chi_c(\mathcal L_\psi)=-1.
\end{equation}
Here $\chi_c$ denotes the compactly supported Euler characteristic. The last equality follows from the Grothendieck--Ogg--Shafarevich formula: the Swan conductors of $\mathcal L_\psi$ at $0$ and $\infty$ are $0$ and $1$, respectively. The same rank and Euler characteristic statements hold for $\iota^*V_j$.

Write $*_{!}$ for multiplicative convolution with compact supports, and define
\begin{equation}\label{eq:convolution}
 \mathcal P=V_a[1]*_{!}V_b[1]*_{!}(\iota^*V_c)[1]*_{!}(\iota^*V_d)[1].
\end{equation}
The shift $[1]$ denotes the cohomological shift. Expanding the four Gauss sums and applying multiplicative character orthogonality gives
\begin{align}\label{eq:trace-sum}
 &\frac1N\sum_{\chi\in X}\chi(t)U_a(\chi)U_b(\chi)
 \overline{U_c(\chi)U_d(\chi)}\notag\\
 &\quad=q^{-2}\sum_{\substack{x,y,z,w\in\F_q^\times\\x^a y^b z^{-c}w^{-d}=t^{-1}}}
 \psi(x+y+z+w)\notag\\
 &\quad=q^{-2}\tr\bigl(\Frob_{t^{-1}}\mid\mathcal P_{\overline{t^{-1}}}\bigr).
\end{align}
The last trace is the alternating trace on the stalk complex. Since $\psi$ is real, complex conjugation of a Gauss sum reverses its multiplicative character. The four signs from the shifts cancel in the trace formula.

\subsubsection*{Nonvanishing of the formal character difference}
The power-map decomposition in the proof of Proposition 2 of~\cite{RL} identifies each shifted pushforward, geometrically, with a hypergeometric object (a convolution of basic factors and a punctual translation). Inversion sends basic factors to basic factors with the inverse embedding. Section 2 of~\cite{RL} states that such convolutions are perverse in the derived category itself. Thus every partial convolution in~\eqref{eq:convolution} is perverse. Its compactly supported Euler characteristic is $1$: for any two factors or partial products $A,B$, functoriality of compact supports and the K\"unneth formula give $\chi_c(A*_{!}B)=\chi_c(A)\chi_c(B)$, and each shifted factor has Euler characteristic $1$ by~\eqref{eq:eulerV}. We use the hypergeometric quotient only to compute the formal invariant $\Psi_2$. Geometrically, a factor $[j]_*(\mathcal L_\psi[1])$, with odd part $u$ of $j$, has a list of basic hypergeometric factors indexed by the characters $\xi$ satisfying $\xi^u=1$. Write $P_j=V_j[1]$. Since $[j]$ is finite and $\psi=\bar\psi$, Verdier duality gives $DP_j\simeq P_j(1)$. Thus $\iota^*P_j\simeq(\iota^*DP_j)(-1)$. The object $\iota^*DP_j$ represents the convolution dual in the hypergeometric quotient, and the Tate twist does not affect its geometric class. Hence the negative factors contribute $-L_{u(j)}$ to $\Psi_2$, where $L_u$ is defined below.

In the notation of~\cite[Lemma 1]{RL}, nonvanishing of $\Psi_2(\mathcal P)$ implies $\mathcal H^0(\mathcal P)=0$, including at singular points. To verify the hypothesis, let $u(j)$ denote the odd part of $j$ and put
\[
 L_u=\sum_{\xi^u=1}[\xi]
\]
in the free abelian group on geometric tame characters. Distinct integers in $[H,2H)$ have distinct odd parts: if their odd parts coincide, their ratio is a nontrivial integral power of $2$ or its reciprocal. Moreover, the $L_u$ for distinct odd $u$ are linearly independent. Indeed, in a nonzero finite relation, take the largest $u$ with nonzero coefficient. A character of exact order $u$ occurs in $L_u$ but not in any $L_v$ with $v<u$, so its coefficient cannot vanish. Since the two multisets in the lemma differ, the formal difference
\[
 L_{u(a)}+L_{u(b)}-L_{u(c)}-L_{u(d)}
\]
is nonzero. This proves the required vanishing of $\mathcal H^0(\mathcal P)$.

\subsubsection*{A linear bound for the generic rank}
Let $P$ be a partial convolution, and let $r$ be the generic rank of $\mathcal H^{-1}(P)$. Let $V[1]$ be the next factor, where $V$ is lisse on $\Gm$ of rank $u$ and $\chi_c(V)=-1$. We claim that
\begin{equation}\label{eq:rank}
 \rank_{\mathrm{gen}}\mathcal H^{-1}(P*_{!}V[1])\le u+r.
\end{equation}
At a generic geometric point $t$, compactly supported base change identifies the convolution stalk with
\[
 R\Gamma_c(\Gm,P\otimes W)[1],\qquad W(x)=V(t/x).
\]
Since the convolution is perverse, its generic stalk is concentrated in degree $-1$. Thus the left-hand side of~\eqref{eq:rank} is $\chi_c(P\otimes W)$.

Choose a dense open subset $U\subset\Gm$ on which $P$ is $E[1]$ for a lisse sheaf $E$ of rank $r$, and write $S=\Gm\setminus U$. Additivity of Euler characteristics gives
\begin{align*}
 \chi_c(P)&=-\chi_c(U,E)+\sum_{s\in S}\chi(P_s),\\
 \chi_c(P\otimes W)&=-\chi_c(U,E\otimes W)+u\sum_{s\in S}\chi(P_s).
\end{align*}
By the Grothendieck--Ogg--Shafarevich formula (see, for example,~\cite[Theorem 4.2]{Michel}), the rank terms cancel in the difference. At every $s\in S$, the sheaf $W$ is lisse, so $\Swan_s(E\otimes W)=u\Swan_s(E)$; the interior Swan terms cancel as well. Consequently the exact identity is
\begin{equation}\label{eq:euler-difference}
 \chi_c(P\otimes W)-u\chi_c(P)
 =\sum_{v=0,\infty}\bigl(\Swan_v(E\otimes W)-u\Swan_v(E)\bigr).
\end{equation}
No vanishing hypothesis on $\mathcal H^0(P)$ at intermediate steps is needed. At the two boundary points $v=0,\infty$, one has
\begin{equation}\label{eq:swan}
 \Swan_v(E\otimes W)\le u\,\Swan_v(E)+r\,\Swan_v(W).
\end{equation}
For each upper-numbering ramification group $I$ the space $E^I\otimes W^I$ is contained in $(E\otimes W)^I$. Taking codimensions gives the corresponding tensor-product inequality and integration over the positive ramification filtration gives~\eqref{eq:swan}.

Substituting~\eqref{eq:swan} into~\eqref{eq:euler-difference} yields
\begin{align*}
 \chi_c(P\otimes W)&\le u\chi_c(P)
 +r\bigl(\Swan_0(W)+\Swan_\infty(W)\bigr)\\
 &=u+r.
\end{align*}
Here $\chi_c(P)=1$ by multiplicativity, while the total Swan conductor of $W$ is $1$ by~\eqref{eq:eulerV} and $\chi_c(\Gm)=0$. This proves~\eqref{eq:rank}.

Starting with the rank of the first factor and iterating~\eqref{eq:rank} shows that the generic rank of $\mathcal H^{-1}(\mathcal P)$ is at most
\[
 u(a)+u(b)+u(c)+u(d)\le 8H.
\]
Let $j:U\hookrightarrow\Gm$ be a dense open immersion on which $\mathcal H^{-1}(\mathcal P)$ is lisse, and let $i$ denote the complementary closed immersion. The localization triangle $i_*i^!\mathcal P\to\mathcal P\to Rj_*j^*\mathcal P\to$ and the perverse cosupport condition $\mathcal H^{-1}(i^!\mathcal P)=0$ give an injection $\mathcal H^{-1}(\mathcal P)\hookrightarrow j_*j^*\mathcal H^{-1}(\mathcal P)$. At each missing point, the target stalk is the subspace of inertia invariants, so its dimension is at most the generic rank. The only other possible ordinary cohomology degree, $0$, has already been shown to vanish.

Finally, each shifted factor in~\eqref{eq:convolution} has weight $1$, and $!$ pushforward preserves upper bounds on weights~\cite[(6.2.2)--(6.2.3)]{DeligneWeilII}. Hence $\mathcal P$ has weights at most $4$, and $\mathcal H^{-1}(\mathcal P)$ has weights at most $3$. Each eigenvalue in its stalk has absolute value at most $q^{3/2}$. Combining the stalk dimension bound with~\eqref{eq:trace-sum} proves
\[
 q^{-2}\abs{\tr\bigl(\Frob_{t^{-1}}\mid\mathcal P_{\overline{t^{-1}}}\bigr)}
 \le q^{-2}(8H)q^{3/2}=\frac{8H}{\sqrt q}.
\]
\end{proof}

\subsection{Primitive characters and dyadic bands}\label{sec:bands}
Let $X^*\subset X$ be the set of characters of exact order $N$, and let $\E_*$ denote the uniform average over $X^*$. Write
\[
 B_N=2^{\omega(N)}\frac{N}{\varphi(N)},
\]
where $\omega(N)$ is the number of distinct prime factors of $N$ and $\varphi$ is Euler's totient function. We have $B_N=N^{o(1)}$: indeed $N/\varphi(N)\le2^{\omega(N)}$, and $N\ge k!$ when $k=\omega(N)$.

\begin{lemma}[Primitive fourth moment]\label{lem:primitive}
Under the hypotheses of Lemma~\ref{lem:fourth},
\begin{equation}\label{eq:primitive}
 \abs{\E_* U_a U_b\overline{U_cU_d}}\le\frac{8B_NH}{\sqrt q}.
\end{equation}
\end{lemma}
\begin{proof}
Fix a generator $\chi_0$ of $X$ and write $\chi=\chi_0^j$. The indicator of primitivity is
\[
 \mathbf 1_{\gcd(j,N)=1}=\sum_{e\mid N}\mu(e)\mathbf 1_{e\mid j},
\]
where $\mu$ is the M\"obius function. For each divisor $e$ of $N$, the indicator $\mathbf 1_{e\mid j}$ is the average of $\chi(t)$ over the subgroup of order $e$ in $\F_q^\times$. Apply Lemma~\ref{lem:fourth} to every such twist, sum over the $2^{\omega(N)}$ squarefree divisors, and multiply by $N/\varphi(N)$ to normalize the primitive average.
\end{proof}

\begin{lemma}[Band maximum]\label{lem:band}
Let $H\ge1$ be an integer, let $I\subset[H,2H)\cap\Z$, and let $w_k\in\C$ be independent of $\chi$ with $|w_k|\le H^{-1}$. For
\[
 T_\chi(x)=\sum_{k\in I}w_kU_k(\chi)\e^{2\pi ikx},\qquad x\in\T=\mathbb R/\Z,
\]
one has
\begin{equation}\label{eq:band}
 \E_*\norm{T_\chi}_\infty^4\ll H^{-1}+\frac{B_NH}{\sqrt q}.
\end{equation}
\end{lemma}
\begin{proof}
The trigonometric polynomial $T_\chi^2$ has at most $2H+1$ frequencies. By Cauchy--Schwarz and Parseval, with normalized measure on $\T$,
\[
 \norm{T_\chi}_\infty^4\le(2H+1)\int_0^1|T_\chi(x)|^4\,dx.
\]
Expanding the integral leaves only the quadruples with $a+b=c+d$. At most $2H^2$ quadruples satisfy $\{a,b\}=\{c,d\}$ as multisets; their Gauss sum products have absolute value at most $1$. There are at most $H^3$ remaining quadruples, each controlled by~\eqref{eq:primitive}. Since the weight of each term is at most $H^{-4}$, the averaged integral is
\[
 \ll H^{-2}+H^3H^{-4}\frac{B_NH}{\sqrt q}
 = H^{-2}+\frac{B_N}{\sqrt q}
\]
Multiplying by $2H+1$ proves~\eqref{eq:band}.
\end{proof}

For a fixed $0<\eta<1/2$ set $D=\lfloor q^{1/2-\eta}\rfloor$. Partition the positive frequencies $1\le k<D$ into dyadic bands $I_H=[H,2H)\cap[1,D)\cap\Z$, where $H=2^j$ and $j\ge0$. Applying Lemma~\ref{lem:band} and the fourth-moment inequality gives, for any such deterministic weights,
\begin{align}\label{eq:dyadic}
 \E_*\sum_{H<D}\norm{T_{\chi,H}}_\infty
 &\ll\sum_{H<D}H^{-1/4}
 +\left(\frac{B_N}{\sqrt q}\right)^{1/4}\sum_{H<D}H^{1/4}\notag\\
 &\ll 1+\left(\frac{B_ND}{\sqrt q}\right)^{1/4}=O(1).
\end{align}
The sums here are over powers of two; the last assertion uses $B_N=q^{o(1)}$.

\subsection{Short interval sums and approximation}\label{sec:short}
Theorem 2 of Bourgain and Chang~\cite{BC}, used with $\varepsilon=1/4$, gives a power saving for sums of the additive character over sufficiently long geometric progressions. In the present setting the order of a primitive element is $N$. For every proper subfield of $\F_q$ of order $2^\nu$ we have $2^\nu\le\sqrt q$, hence
\[
 \gcd(2^\nu-1,N)<q^{-1/4}N
\]
for sufficiently large $q$. Consequently there exists an absolute $\delta>0$ such that, uniformly in primitive $g$, starting point $s$, and $q^{1/4}<L\le N$,
\begin{equation}\label{eq:BC}
 \abs{\sum_{j=0}^{L-1}\psi(g^{s+j})}\ll Lq^{-\delta}.
\end{equation}
The starting point can be incorporated into the nonzero coefficient of the additive character. For $L\le q^{1/4}$ the trivial bound $L$ suffices.

For primitive $g$ define $z_j=\psi(g^j)+N^{-1}$. The identity $\sum_{j=0}^{N-1}\psi(g^j)=-1$ gives $\sum_jz_j=0$. Define a continuous, real, $1$-periodic piecewise linear function $P_g$ by $P_g(0)=0$ and
\begin{equation}\label{eq:primitive-path}
 P'_g(x)=\frac{N}{\sqrt q}z_j,\qquad \frac jN<x<\frac{j+1}{N}.
\end{equation}
Let $\|y\|_{\T}$ denote the distance to the nearest integer. For all $x,y\in\T$, the bounds just established imply
\begin{equation}\label{eq:modulus}
 |P_g(x-y)-P_g(x)|\ll q^{-1/4}+q^{1/2-\delta}\|y\|_{\T}.
\end{equation}
Integrate along the shorter circular arc. There are at most $N\|y\|_{\T}$ complete cells, with at most two partial endpoint cells. Their uncentered character sum is bounded by the trivial estimate if the number of complete cells is at most $q^{1/4}$ and by~\eqref{eq:BC} otherwise. The partial cells and the centering term contribute $O(q^{-1/2})$ after normalization.

Now take $\eta=\min(\delta/2,1/8)$ and use the $D$ from Section~\ref{sec:bands}. Let
\[
 F_D(y)=D^{-1}\abs{\sum_{j=0}^{D-1}\e^{2\pi ijy}}^2
\]
be the Fej\'er kernel, of degree $D-1$. It is nonnegative and has integral $1$. The geometric sum formula implies
\[
 F_D(y)\ll\min\left(D,\frac{1}{D\|y\|_{\T}^2}\right),
 \qquad \int_{\T}\|y\|_{\T}F_D(y)\,dy\ll\frac{\log(2D)}D.
\]
Integrating~\eqref{eq:modulus} against $F_D$ gives the uniform approximation
\begin{equation}\label{eq:fejer}
 \norm{P_g-F_D*P_g}_\infty
 \ll q^{-1/4}+q^{1/2-\delta}\frac{\log(2D)}{D}=o(1),
\end{equation}
where the convolution is now the usual convolution on $\T$. The error tends to zero uniformly over all primitive $g$. The choice of $\eta$ ensures both $B_ND/\sqrt q=o(1)$ and $q^{1/2-\delta}\log(2D)/D=o(1)$.

\subsection{Proof of the interval-sum theorem}\label{sec:finish}
For a primitive element $g$, let $\chi_g$ be the multiplicative character defined by $\chi_g(g)=\e^{-2\pi i/N}$. The correspondence between primitive elements and primitive characters is bijective: if $g=g_0^d$, then $\chi_g=\chi_{g_0}^{d^{-1}\bmod N}$.

Use the Fourier convention
\[
 \widehat P_g(k)=\int_0^1P_g(x)\e^{-2\pi ikx}\,dx.
\]
For $0<k<D<N$, integrating~\eqref{eq:primitive-path} on each cell and using $\widehat{P'_g}(k)=2\pi ik\widehat P_g(k)$ yields
\begin{equation}\label{eq:fourier}
 \widehat P_g(k)=\frac{\e^{-\pi ik/N}}{2\pi ik}
 \frac{\sin(\pi k/N)}{\pi k/N}U_k(\chi_g).
\end{equation}
The discrete Fourier sum of the $z_j$ for such $k$ is precisely $G(\chi_g^k)$; the constant centering term has no nonzero Fourier coefficient.

Fej\'er convolution multiplies this coefficient by $1-k/D$. Thus the positive-frequency part of $F_D*P_g-\widehat P_g(0)$ is the sum of the polynomials of Section~\ref{sec:bands} with deterministic weights
\[
 w_k=\left(1-\frac{k}{D}\right)\frac{\e^{-\pi ik/N}}{2\pi ik}
 \frac{\sin(\pi k/N)}{\pi k/N},
\]
which satisfy $|w_k|\le1/H$ on $I_H$. The negative-frequency part is its complex conjugate, since $P_g$ is real. By~\eqref{eq:dyadic} and the bijection of primitive elements and characters,
\[
 \E_{g\ \mathrm{primitive}}\norm{F_D*P_g-\widehat P_g(0)}_\infty\ll1.
\]
Combining this with the uniform error~\eqref{eq:fejer}, for each sufficiently large $q$ there is at least one primitive $g$ with
\[
 \norm{P_g-\widehat P_g(0)}_\infty\le C_0
\]
for an absolute constant $C_0$. For all integer $s$ and $0\le L\le N$, the definition of $P_g$ gives
\begin{align*}
 \abs{\sum_{j=0}^{L-1}\psi(g^{s+j})}
 &=\abs{\sqrt q\left(P_g\left(\frac{s+L}N\right)-P_g\left(\frac{s}N\right)\right)-\frac LN}\\
 &\le2C_0\sqrt q+1.
\end{align*}
\qed

\section{Functional limit law and Schmidt's conjecture}\label{sec:functional}
\subsection{Joint equidistribution at fixed odd frequencies}\label{sec:equi}
The characteristic-two identity $\psi(x^2)=\psi(x)$ and the substitution $x=y^2$ in the Gauss sum give $U_{2k}(\chi)=U_k(\chi)$ for every $\chi$. Hence $U_k=U_{o(k)}$, where $o(k)$ denotes the odd part of $k$.

\begin{lemma}[Mixed moments]\label{lem:mixed}
Let $u_1,\ldots,u_d$ be distinct positive odd integers, and let $\boldsymbol e=(e_1,\ldots,e_d)\in\Z^d\setminus\{0\}$. Write $z^{[e]}=z^e$ if $e\ge0$ and $z^{[e]}=\overline z^{-e}$ if $e<0$. Put $R=\sum_i|e_i|u_i$. Then, uniformly in $t\in\F_q^\times$,
\begin{equation}\label{eq:mixed}
 \abs{\frac1N\sum_{\chi\in X}\chi(t)\prod_{i=1}^d U_{u_i}(\chi)^{[e_i]}}
 \le \frac{R}{\sqrt q}.
\end{equation}
For uniformly chosen primitive characters, the vector $(U_{u_1},\ldots,U_{u_d})$ converges in distribution to independent uniform unit-circle variables as $q=2^m\to\infty$, with the $u_i$ fixed.
\end{lemma}
\begin{proof}
The geometric argument of Lemma~\ref{lem:fourth} applies to $r=\sum_i|e_i|$ factors instead of four. For each $e_i>0$ use $e_i$ copies of $V_{u_i}[1]$ and for $e_i<0$ use $-e_i$ copies of $(\iota^*V_{u_i})[1]$. The formal character difference is $\sum_i e_i L_{u_i}$, nonzero by the linear independence proved in Section~\ref{sec:fourth}. The hypergeometric description in~\cite[Sections 2--3, Lemma 1 and the proof of Proposition 2]{RL} gives perversity and Euler characteristic $1$ for the partial convolutions and vanishing of $\mathcal H^0$ for the final convolution. Iterating~\eqref{eq:rank} bounds the generic rank by $R$, and the stalk dimension is at most $R$ by the same cosupport argument. The weight of $\mathcal H^{-1}$ is at most $r-1$. Character orthogonality gives the stalk trace at $t^{-1}$, multiplied by $(-1)^rq^{-r/2}$. Hence its absolute value is at most $Rq^{-1/2}$, proving~\eqref{eq:mixed}.

The primitive-character sieve used in Lemma~\ref{lem:primitive} bounds the corresponding primitive average by $RB_N/\sqrt q=o(1)$. For large enough $q$, all $U_{u_i}$ on primitive characters have modulus one, because $u_i<N$. Thus conjugate powers agree with negative powers. The mixed moment at the zero vector is $1$. The Weyl criterion on the finite-dimensional torus now gives the asserted joint convergence.
\end{proof}

\subsection{Functional limit theorem and moment convergence}\label{sec:limit}
Choose $g$ uniformly among the primitive elements of $\F_q^\times$. Set $Q_g=P_g-\widehat P_g(0)$, where $P_g$ is defined in~\eqref{eq:primitive-path}. For a real continuous function $f$ on $\T$, write $\operatorname{osc} f=\max f-\min f$. Let $(Z_u)_{u\ge1,\ u\text{ odd}}$ be independent random variables uniformly distributed on the unit circle. Consider the real random Fourier series
\begin{equation}\label{eq:limit-series}
 F(x)=\frac1\pi\sum_{k\ge1}\frac{\operatorname{Im}(Z_{o(k)}\e^{2\pi ikx})}{k},
\end{equation}
where the series is taken in dyadic bands. Related random Fourier series occur in work of Kowalski and Sawin~\cite{KowalskiSawin} and Hussain~\cite{Hussain} on exponential-sum paths and Dirichlet character sums, respectively. Here the phases at $k$ and $2k$ coincide by the Frobenius identity.

\begin{lemma}\label{lem:random-band}
Let $(Y_u)_{u\text{ odd}}$ be independent complex random variables of mean zero with $|Y_u|\le2$. For an integer $H\ge1$, a deterministic subset $I\subset[H,2H)\cap\Z$ and weights $|w_k|\le1/H$, define
\[
 T_H(x)=\sum_{k\in I}w_k Y_{o(k)}\e^{2\pi ikx}.
\]
Then $\E\norm{T_H}_\infty^4\ll H^{-1}$ and $\E\norm{T_H}_\infty\ll H^{-1/4}$, with absolute constants.
\end{lemma}
\begin{proof}
The odd parts are distinct within each band. In the fourth-moment expansion, independence and centering eliminate any term with a variable appearing only once. There are $O(H^2)$ remaining quadruples, each of expected absolute size $O(H^{-4})$ including the weights. The integral of the expected fourth power is therefore $O(H^{-2})$. The same Parseval and Cauchy--Schwarz estimate as in Lemma~\ref{lem:band} multiplies this by at most $2H+1$ to give the first bound; the second follows by H\"older's inequality.
\end{proof}

Taking $Y_u=Z_u$ proves that the sum of the sup norms of the dyadic bands of~\eqref{eq:limit-series} has finite expectation. Therefore the series converges almost surely uniformly to a continuous function. Its tail with $k\ge M$ has expected sup norm $O(M^{-1/4})$ for dyadic $M$. The same estimate holds for the subseries with $o(k)\ge M$, since this restriction selects deterministic subsets of bands with $k\ge M$.

\begin{proof}[Proof of Theorem~\ref{thm:limit}]
For a fixed dyadic integer $M\ge2$, let $S_{g,<M}$ be the Fourier sum of $Q_g$ over $0<|k|<M$, and let $F_{<M}$ be the corresponding frequency truncation of~\eqref{eq:limit-series}. Formula~\eqref{eq:fourier}, Lemma~\ref{lem:mixed}, and $U_k=U_{o(k)}$ give $S_{g,<M}\Rightarrow F_{<M}$ in the uniform topology. This follows from the continuous dependence of a finite trigonometric polynomial on its coefficients.

With $D$ and $\eta$ as in Section~\ref{sec:short}, for $D>M$, Lemma~\ref{lem:band}, summed over dyadic $H\ge M$, bounds the expected sup norm of the Fej\'er-smoothed tail by
\[
 \ll M^{-1/4}+(B_ND/\sqrt q)^{1/4}.
\]
The difference between the ordinary and Fej\'er coefficients at $0<|k|<M$ contributes $O(M/D)$ by~\eqref{eq:fourier}. By~\eqref{eq:fejer} the uniform smoothing error is $o(1)$. Consequently
\begin{equation}\label{eq:finite-tail}
 \limsup_{q\to\infty}\E_g\norm{Q_g-S_{g,<M}}_\infty\ll M^{-1/4}.
\end{equation}
The limiting series satisfies $\E\norm{F-F_{<M}}_\infty\ll M^{-1/4}$ as just proved. For every bounded Lipschitz functional on $C(\T)$, finite-dimensional convergence and these two tail bounds imply convergence of expectations, by taking $q\to\infty$ for fixed $M$ and then $M\to\infty$. Hence $Q_g\Rightarrow F$ in $C(\T)$ equipped with the sup norm.

Both extrema of the piecewise linear $Q_g$ are attained at cell boundaries, and each ordered pair of cell boundaries is represented by a cyclic interval. The centering error in the normalized interval sum is at most $q^{-1/2}$. With $A_q(g)$ as defined in~\eqref{eq:Aq}, it follows that
\[
 |A_q(g)-\operatorname{osc} Q_g|\le q^{-1/2}.
\]
Since oscillation is $2$-Lipschitz in the sup norm, the continuous mapping theorem proves the stated distributional limit.
\end{proof}

\begin{corollary}[Schmidt's conjecture on Galois sequences]\label{cor:schmidt}
Let $Y_N$ be uniformly distributed over the maximal-length (Galois) sequences of length $N=2^m-1$, and let $W(Y_N)$ denote the maximum PSL over their cyclic shifts. Then
\[
 \lim_{m\to\infty}\frac{\E W(Y_N)}{\sqrt N}
 =\E[\operatorname{osc}F]<\infty.
\]
In particular, Conjecture 3.4.9 of~\cite{SchmidtSurvey} holds.
\end{corollary}
\begin{proof}
For each fixed dyadic $M$, the polynomials $S_{g,<M}$ are uniformly bounded in sup norm by~\eqref{eq:fourier} and $|U_k|\le1$. The finite-frequency convergence in the proof of Theorem~\ref{thm:limit} thus gives
\[
 \lim_{q\to\infty}\E_g[\operatorname{osc}S_{g,<M}]
 =\E[\operatorname{osc}F_{<M}].
\]
By the $2$-Lipschitz property of oscillation,~\eqref{eq:finite-tail}, the random tail bound, and the centering error $|A_q(g)-\operatorname{osc}Q_g|\le q^{-1/2}$, we obtain
\[
 \limsup_{q\to\infty}\big|\E_g A_q(g)-\E[\operatorname{osc}F]\big|
 \ll M^{-1/4}.
\]
The expectation on the right of the asserted limit is finite by Lemma~\ref{lem:random-band} and summation over dyadic bands. Letting $M\to\infty$ proves convergence of $\E_g A_q(g)$.

Every Galois sequence has a representation $(\psi(g^{s+i}))_{0\le i<N}$ with $g$ primitive and $s$ modulo $N$. The $N\varphi(N)$ pairs $(g,s)$ have orbits of size $m$ under $(g,s)\mapsto(g^2,s)$, and all pairs in an orbit represent the same sequence by trace invariance under squaring. Since there are exactly $N\varphi(N)/m$ Galois sequences~\cite[Section 3.4]{SchmidtSurvey}, each sequence has exactly $m$ representations. Uniformly choosing $(g,s)$ therefore gives the uniform law of $Y_N$. The maximum over cyclic shifts is independent of $s$ and equals $\sqrt q\,A_q(g)$ by~\eqref{eq:Aq}. Consequently $\E W(Y_N)/\sqrt N=\sqrt{q/N}\,\E_g A_q(g)$, which gives the result since $q/N\to1$.
\end{proof}

\begin{proposition}[All fixed positive moments]\label{prop:all-moments}
With $Y_N$, $W(Y_N)$ and $F$ as in Corollary~\ref{cor:schmidt}, put $X_N=W(Y_N)/\sqrt N$. For every real $p>0$,
\[
 \sup_{m\ge2}\E X_{2^m-1}^{p}<\infty,
 \qquad
 \lim_{m\to\infty}\E X_{2^m-1}^{p}=\E[(\operatorname{osc}F)^p]<\infty.
\]
In particular, the variances converge. For every integer $r\ge2$ there is a constant $C_r$, independent of $m$, such that for $t,R>0$,
\[
 \Pr(X_N>t)\le C_r t^{-2r},\qquad
 \E[X_N\mathbf1_{\{X_N>R\}}]\le C_r R^{1-2r}.
\]
\end{proposition}
\begin{proof}
Fix an integer $r\ge2$. For a band polynomial $T_\chi$ as in Lemma~\ref{lem:band}, the polynomial $T_\chi^r$ has at most $rH+1$ frequencies. Thus
\[
 \norm{T_\chi}_\infty^{2r}\le(rH+1)\int_0^1|T_\chi(x)|^{2r}\,dx.
\]
In the expansion of the integral, the indices $a_1,\ldots,a_r,b_1,\ldots,b_r$ satisfy $\sum_i a_i=\sum_i b_i$. There are at most $r!H^r$ tuples whose two multisets coincide, and at most $H^{2r-1}$ other tuples, since the last index is determined by the others. For the Fej\'er bands used below all indices are positive and less than $D<N$ for sufficiently large $q$. Hence, on primitive characters, $\chi^j$ is nontrivial for every index $j$ and $U_j\overline{U_j}=1$. After replacing each index by its odd part, we may therefore cancel common conjugate pairs exactly on this primitive average. For a nonmatching tuple the resulting signed exponent vector is nonzero, since distinct indices within the band have distinct odd parts. Applying Lemma~\ref{lem:mixed} to the reduced product, with $R\le4rH$, and then the primitive-character sieve bounds the corresponding primitive mixed moment by $4rB_NH/\sqrt q$. No cancellation is made on the unrestricted character average. Each product of weights has modulus at most $H^{-2r}$. Consequently
\begin{equation}\label{eq:high-band}
 \E_*\norm{T_\chi}_\infty^{2r}\ll_r H^{1-r}+\frac{B_NH}{\sqrt q}.
\end{equation}
Here and below $r$ is fixed and the implied constants may depend on $r$. For the Fej\'er weights in Section~\ref{sec:finish}, Minkowski's inequality in $L^{2r}$ and the reality of $Q_g$ give
\begin{align*}
 (\E_g\norm{F_D*Q_g}_\infty^{2r})^{1/(2r)}
 &\ll_r \sum_{H<D}\left(H^{-(r-1)/(2r)}+
 (B_NH/\sqrt q)^{1/(2r)}\right)\\
 &\ll_r 1+(B_ND/\sqrt q)^{1/(2r)}.
\end{align*}
The sums are over powers of two. With the choice of $D$ in Section~\ref{sec:short}, the second term tends to zero. By the uniform approximation~\eqref{eq:fejer}, which is unchanged by subtracting the mean, we obtain $\sup_q\E_g\norm{Q_g}_\infty^{2r}<\infty$ (absorbing the finitely many small fields). The estimate $|A_q(g)-\operatorname{osc}Q_g|\le q^{-1/2}$ and the inequality $\operatorname{osc}Q_g\le2\norm{Q_g}_\infty$ imply $\sup_q\E_g A_q(g)^{2r}<\infty$. By the representation count in the proof of Corollary~\ref{cor:schmidt}, $X_N$ has the law of $\sqrt{q/N}\,A_q(g)$, so its $2r$-th moment is uniformly bounded. Markov's inequality and $x\mathbf1_{x>R}\le x^{2r}R^{1-2r}$ for $x\ge0$ give the two tail estimates.

Finally, fix $p>0$ and choose an integer $r\ge2$ with $2r>p$. The bound just proved gives $\E[X_N^p\mathbf1_{\{X_N>S\}}]\le C_r S^{p-2r}$ for $S>0$, hence uniform integrability of $X_N^p$. Theorem~\ref{thm:limit} and $q/N\to1$ give $X_N\Rightarrow\operatorname{osc}F$. Applying convergence in distribution to bounded continuous truncations of $x^p$, and then removing the truncation using uniform integrability, proves the asserted moment convergence and finiteness. Taking $p=1,2$ gives convergence of variances.
\end{proof}

\section{Variational endpoints and extremal truncations}\label{sec:variational-all}
\subsection{Variational characterization of the endpoints}\label{sec:constant}
Write $e(x)=\exp(2\pi i x)$. For each positive odd integer $u$ choose a unit complex number $z_u$. The real mean-zero function $f_z\in L^2(\T)$ is specified by
\begin{equation}\label{eq:phase-family}
 \widehat f_z(k)=\frac{z_{o(k)}}{2\pi i k}\quad(k>0),\qquad
 \widehat f_z(-k)=\overline{\widehat f_z(k)}.
\end{equation}
We allow $\mathcal O(f_z)=+\infty$ for unbounded functions. The deterministic phase space is a countable product of circles, compact and metrizable. The map into $L^2$ is continuous by the square summability of the coefficient magnitudes. Both $\mathcal O$ and $V_\alpha$ are lower semicontinuous for $L^2$ convergence. For the first assertion, a bounded oscillation and zero mean bound both endpoints, and an almost-everywhere convergent subsequence then bounds the values of the limit by the limiting interval. For the second, the map $f\mapsto f(x+t)-f(x)$ is continuous from $L^2(\T)$ to $L^2(\T\times(0,\alpha))$, and the essential sup norm is lower semicontinuous. Thus both minima over $z$ are attained. They are finite: for $z_u=1$ the function is the mean-zero sawtooth $1/2-\{x\}$ almost everywhere.

\begin{lemma}\label{lem:bounded-local}
If $V_\alpha(f)<\infty$ for $f\in L^2(\T)$ and $\alpha>0$, then $\mathcal O(f)<\infty$.
\end{lemma}
\begin{proof}
For almost every $t\in(0,\alpha)$ the essential sup norm of the translation difference is at most $V_\alpha(f)$. Continuity of translations in $L^2$ and lower semicontinuity of the essential sup norm extend this to all $t\in[0,\alpha]$. Every translation can be written as a sum of at most $\lceil1/\alpha\rceil$ such translations. The bound for all differences implies, by Fubini, an essential range of length at most $\lceil1/\alpha\rceil V_\alpha(f)$.
\end{proof}

\begin{theorem}\label{thm:variational}
For every $0<\alpha\le1$,
\[
 \kappa_\alpha=\min_z V_\alpha(f_z),\qquad \kappa=\min_z\mathcal O(f_z).
\]
In particular, the minima are taken over all deterministic admissible phases, not only over continuous realizations of the random series.
\end{theorem}
\begin{proof}
The deterministic minima are no larger than the essential infima, since the random series belongs almost surely to the phase family. For the converse fix any bounded $f=f_z$ and put $R=\mathcal O(f)$. Write $K_D$ for the Fej\'er kernel with multiplier $(1-|k|/D)_+$ and $Q_l=K_{2^l}*f$. The identity $\widehat f(2k)=\widehat f(k)/2$ shows that, for integers $J,L\ge1$,
\begin{align*}
 A&=L^{-1}\sum_{l=J}^{J+L-1}Q_l, &
 A_-&=L^{-1}\sum_{l=J-1}^{J+L-2}Q_l,\\
 H&=A-\tfrac12 A_-(2\,\cdot)
\end{align*}
has only odd frequencies. To restore the doubling constraint set
\[
 T=\sum_{r\ge0}2^{-r}H(2^r\,\cdot)
   =A+\sum_{r\ge1}2^{-r}(A-A_-)(2^r\,\cdot).
\]
All series here converge uniformly. Positivity of the kernels implies that all $Q_l$ take values in the same interval of length $R$, and that $V_\alpha(A)\le V_\alpha(f)$. Since $A-A_-=(Q_{J+L-1}-Q_{J-1})/L$, we have
\begin{equation}\label{eq:smooth-phase}
 \norm{T-A}_\infty\le R/L,
 \qquad V_\alpha(T)\le V_\alpha(f)+2R/L.
\end{equation}
The positive Fourier coefficients of $T$ are $w_{o(k)}z_{o(k)}/(2\pi i k)$, where
\[
 w_u=L^{-1}\sum_{l=J}^{J+L-1}(1-u/2^l)_+.
\]
Only finitely many $w_u$ are nonzero and $1-w_u\le u/2^J$ for $u<2^J$.

Choose independent unit variables $X_u$ with means $w_u z_u$, using the Poisson kernel on the unit circle centered at $w_u z_u$ when $w_u>0$ and Haar measure when $w_u=0$. Because $w_u<1$ and only finitely many variables have changed distribution, this product law is absolutely continuous with respect to the Haar product. Consequently $V_\alpha(f_X)\ge\kappa_\alpha$ almost surely. The centered variables $Y_u=X_u-w_u z_u$ are independent, have modulus at most $2$, and satisfy $\E|Y_u|\le\sqrt{1-w_u^2}$.

In the setting of Lemma~\ref{lem:random-band}, at most $4B^2$ quadruples survive centering in a band $[B,2B)$, and hence $\E\int|T_B|^4\le64/B^2$. The square of the polynomial has at most $2B$ frequencies. Thus $\E\|T_B\|_\infty\le(128/B)^{1/4}$. Summing over dyadic $B\ge B_0$ gives a bound $26B_0^{-1/4}$ for the tail, also valid after taking imaginary parts and dividing by $\pi$. On frequencies $k<B_0\le2^J$, the expected modulus of $Y_{o(k)}$ is at most $\sqrt{2k/2^J}$. Taking $B_0=2^{\lfloor2J/3\rfloor}$ and summing $k^{-1}$ times this bound gives
\begin{equation}\label{eq:explicit-rounding}
 \E\norm{f_X-T}_\infty\le35\,2^{-J/6}.
\end{equation}
The continuous representative of $f_X$ exists almost surely by the summable expected band norms. Combining~\eqref{eq:smooth-phase} and~\eqref{eq:explicit-rounding} with the $2$-Lipschitz property of $V_\alpha$ gives
\[
 \kappa_\alpha\le V_\alpha(f)+2R/L+70\,2^{-J/6}.
\]
Letting $J,L$ tend to infinity proves the converse, with Lemma~\ref{lem:bounded-local} applied to any finite local minimizer. Taking $\alpha=1$ proves the global assertion.
\end{proof}

\begin{corollary}\label{cor:positive}
For every bounded deterministic $f_z$ and every $\varepsilon>0$, the event $V_\alpha(F)<V_\alpha(f_z)+\varepsilon$ has positive probability. In particular $\Pr(\operatorname{osc}F<\kappa+\varepsilon)>0$.
\end{corollary}
\begin{proof}
This follows from Theorem~\ref{thm:variational} and the definition of essential infimum. By Theorem~\ref{thm:limit} and the open-set inequality, $\liminf_{q\to\infty}\Pr_g(A_q(g)<\kappa+\varepsilon)>0$.
\end{proof}

\subsection{Strict endpoint bounds and periodic constructions}\label{sec:periodic}
\begin{proposition}\label{prop:strict-lower}
The endpoint satisfies $\kappa>1/\sqrt2$.
\end{proposition}
\begin{proof}
For any bounded member $f=f_z$ of~\eqref{eq:phase-family}, the coefficient identities and Parseval give
\begin{equation}\label{eq:identities}
 f(x)+f(x+1/2)=f(2x),\qquad \int f=0,\qquad \int f^2=1/12.
\end{equation}
Let its essential range be contained in $[-u,v]$ with $u+v=\mathcal O(f)$, and set $X=f(x)$, $Y=f(x+1/2)$. The variables $X,Y,X+Y$ have the same marginal distribution. On the hexagon defined by $X,Y,X+Y\in[-u,v]$ one has
\[
 X^2+Y^2+(X+Y)^2-2(v-u)(X+Y)\le2uv.
\]
Indeed the left side is strictly convex, and it equals $2uv$ at each of the vertices
\[ (v,0),\ (0,v),\ (-u,0),\ (0,-u),\ (v,-u),\ (-u,v). \]
Integration gives $1/4\le2uv\le(u+v)^2/2$, yielding the non-strict lower bound.

If equality holds, then $u=v$ and almost every $(X,Y)$ is a vertex; thus $f$ takes only the values $-u,0,u$. On the other hand, for $0<t<1$ Parseval gives
\begin{equation}\label{eq:increments}
 \int_\T |f(x+t)-f(x)|^2\,dx
 =\frac{2}{\pi^2}\sum_{k\ge1}\frac{\sin^2(\pi kt)}{k^2}=t(1-t).
\end{equation}
The last identity also follows by applying Parseval to an interval indicator of length $t$ after subtracting its mean. The three-valued property implies $\|f(\cdot+t)-f\|_1\le t/u$. Testing the difference quotients against smooth functions shows that its distributional derivative is a measure of total variation at most $1/u$. A one-dimensional function of bounded variation taking finitely many separated values almost everywhere is a finite step function, since each change of value consumes at least $u$ in variation. Hence $\mu=Df$ is a finite atomic measure. Its Fourier coefficients have modulus one for $k\ne0$ and vanish for $k=0$, by~\eqref{eq:phase-family}. Uniqueness of Fourier coefficients for finite measures then implies $\mu*\widetilde\mu=\delta_0-dx$, where $\widetilde\mu$ is reflection and conjugation. This contradicts the atomicity of the left side. The minimum in Theorem~\ref{thm:variational} is attained, so exclusion of equality proves strictness for $\kappa$ itself.
\end{proof}

For an odd positive integer $d$, call a $d$-periodic phase assignment $(a_k)_{k\in\Z}$ admissible if
\[
 |a_k|=1,\qquad a_{2k}=a_k,\qquad a_{-k}=\bar a_k.
\]
In particular $a_0$ is real. Let $B(x)=1/2-\{x\}$ away from the integers, with the midpoint value at the integers, and put
\begin{equation}\label{eq:periodic-phase}
 c_j=\frac1d\sum_{k=0}^{d-1}a_k e(-kj/d),\qquad
 f_a(x)=\sum_{j=0}^{d-1}c_j B(x+j/d).
\end{equation}
The $c_j$ are real; the Fourier coefficients of $f_a$ at $k\ne0$ are $a_k/(2\pi i k)$, so $f_a$ belongs to the deterministic phase family. The variational theorem implies $\kappa\le\mathcal O(f_a)$, and Corollary~\ref{cor:positive} transfers any such oscillation bound to positive-probability events of the continuous limiting process. The right and left limits at the grid points are respectively
\begin{equation}\label{eq:grid-endpoints}
 v_l=\sum_{j=0}^{d-1}c_j\left(\tfrac12-\frac{(l+j)\bmod d}{d}\right),
 \qquad v_l-c_{-l\bmod d}\quad(0\le l<d).
\end{equation}
Between grid points the slope is $-a_0$. Thus the range of these $2d$ limits gives the essential oscillation.

\begin{figure}[tbp]
\centering
\includegraphics[width=0.95\linewidth]{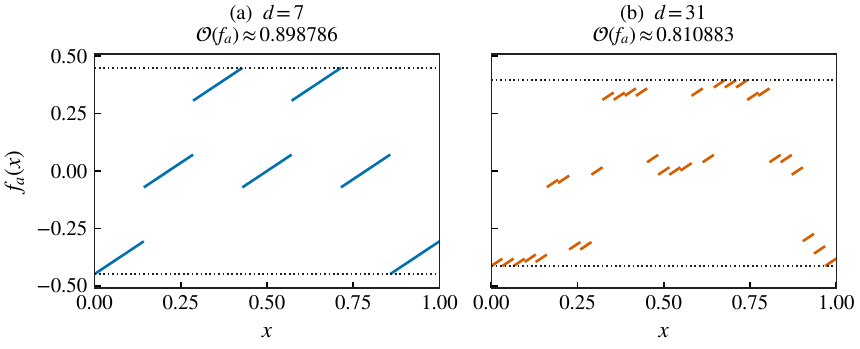}
\caption{The period-$7$ and period-$31$ functions $f_a$ from Proposition~\ref{prop:periodic-bounds}, plotted using~\eqref{eq:grid-endpoints}. Dotted lines indicate the essential ranges.}
\label{fig:periodic-phases}
\end{figure}

\begin{proposition}\label{prop:periodic-bounds}
There are admissible phases of period $7$ with oscillation $(1+2\sqrt7)/7$, and of period $31$ with oscillation strictly less than $810883/10^6$. In particular $\kappa<0.810883$.
\end{proposition}
\begin{proof}
For period $7$ take $a_0=-1$, $a_k=-i$ for residues $1,2,4$, and $a_k=i$ for residues $3,5,6$. The quadratic Gauss sum evaluation~\cite[Sections~1.1 and~1.3]{BEW} gives $c_0=-1/7$ and $c_j=(-1-\sqrt7)/7$ on $1,2,4$, with $c_j=(-1+\sqrt7)/7$ on $3,5,6$. Substitution into~\eqref{eq:grid-endpoints} gives maximum $1/14+\sqrt7/7$ and minimum $-1/14-\sqrt7/7$, as claimed.

For period $31$ let $\zeta=e(1/4096)$, $a_0=-1$, and assign $a_k=\zeta^{p_k}$ on each doubling orbit according to
\begin{center}
\renewcommand{\arraystretch}{1.2}
\begin{tabular}{cll}
\toprule
Representative & Orbit & $p_k$ \\
\midrule
1 & $1,2,4,8,16$   & 2720 \\
3 & $3,6,12,24,17$ & 154 \\
5 & $5,10,20,9,18$ & 1334 \\
\bottomrule
\end{tabular}
\end{center}
Assign the negative orbits the conjugate values. The six orbits partition the nonzero residues, so the assignment is admissible. The phases were found by numerical optimization; the following rational calculation bounds their oscillation.

Set $\pi_0=3141592653589793/10^{15}$. Machin's identity $\pi=16\arctan(1/5)-4\arctan(1/239)$ and the alternating series bounds using $24$ terms give $|\pi-\pi_0|<10^{-15}$. For each cosine in
\[
 c_j=\frac1{31}\sum_{k=0}^{30}\cos\bigl(2\pi(p_k/4096-kj/31)\bigr)
\]
reduce the rational argument modulo one to $[-1/2,1/2)$, replace $\pi$ by $\pi_0$, use the Taylor polynomial through degree $24$, and round down to a multiple of $10^{-9}$. Here $p_0=2048$. The total error is less than $2\cdot10^{-9}$, since the remainder is at most $4^{26}/26!$, the argument error at most $10^{-15}$, and the rounding error less than $10^{-9}$. Each $c_j$ therefore has error less than $2\cdot10^{-9}$. The coefficients of $c_j$ in both endpoints in~\eqref{eq:grid-endpoints} have modulus at most $1/2$, giving endpoint error less than $31\cdot10^{-9}$. The rational computation gives the following minimum and maximum of the approximated endpoints:
\[
 -\frac{398154710747}{961000000000},\qquad
 \frac{381103553291}{961000000000}.
\]
Adding the two endpoint errors to their difference yields the certified upper bound
\[
 \frac{38962916181}{48050000000}<\frac{810883}{1000000}.
\]
The accompanying script \texttt{verify\_period31.py} reproduces the exact rational computation, including the error bounds and final strict inequality. The variational theorem gives the assertion about $\kappa$. Figure~\ref{fig:periodic-phases} shows the two phase constructions.
\end{proof}

\subsection{Extremal truncations and the short-interval endpoint}\label{sec:local}
The distributional limit gives an upper bound for the minimum over primitive elements. For the matching lower bound we use equidistribution of the endpoints of the correlation sums.
\begin{theorem}\label{thm:truncation}
For $q\to\infty$ through powers of two and $2\le n\le N$ with $n/N\to\alpha\in(0,1]$,
\[
 \frac{M_q(n)}{\sqrt q}\longrightarrow\kappa_\alpha.
\]
Furthermore $\kappa_\alpha=\kappa$ for $\alpha\ge1/2$, and $\min_g A_q(g)\to\kappa$.
\end{theorem}
\begin{proof}
\emph{Upper bound.} Fix $\varepsilon>0$. Since the law of $F$ on the separable space $C(\T)$ gives positive mass to $\{f: V_\alpha(f)<\kappa_\alpha+\varepsilon\}$, it has a continuous support point $f$ in that open set. By the functional limit, for every sufficiently large $q$ there is a primitive $g$ with $\|Q_g-f\|_\infty<\varepsilon$. For a continuous $f$ write $\omega_f(t)=\sup_{\|x-y\|_{\T}\le t}|f(x)-f(y)|$ for its modulus of continuity. For $\beta=n/N$ we have
\[
 V_\beta(Q_g)\le V_\alpha(f)+2\varepsilon+\omega_f(|\beta-\alpha|).
\]
The shift identity~\eqref{eq:shift} expresses each autocorrelation of any length-$n$ truncation, including cyclic shifts, as an interval sum of length at most $n$. After normalization it differs from the corresponding increment of $Q_g$ by at most $q^{-1/2}$. Passing to the limit and then to $\varepsilon\downarrow0$ proves the upper bound.

\emph{Uniform compactness for arbitrary primitive elements.} Set $s_g(j)=\psi(g^j)$ and $p_g(j)=Q_g(j/N)$. The discrete mean of $p_g$ equals the integral of $Q_g$, since $Q_g$ is linear between grid points. Thus $p_g$ has mean zero. The discrete difference is
\[
 p_g(j+1)-p_g(j)=q^{-1/2}(s_g(j)+1/N).
\]
With the normalized discrete Fourier convention, the nonzero coefficients are
\begin{equation}\label{eq:discrete-fourier}
 \widehat p_g(k)=\frac{U_k(\chi_g)}{N(e(k/N)-1)},\qquad
 \chi_g(g)=e(-1/N).
\end{equation}
Use the conjugate convention for negative $k$. For $0<|k|\le(N-1)/2$ these coefficients have modulus at most $1/(4|k|)$. Fixed positive frequencies have $U_k=U_{o(k)}$, of modulus one for $q$ large. Along any sequence of primitive elements a subsequence of the phases converges at every fixed odd frequency, by compactness. Let $z$ be the resulting phases. Along that subsequence each fixed finite Fourier truncation of~\eqref{eq:discrete-fourier} converges uniformly to the corresponding finite polynomial of $f_z$. By discrete Parseval, the part of $p_g$ with $|k|>M$ has mean square $O(M^{-1})$, uniformly in $g$. No probabilistic averaging over $g$ is used in this assertion.

\emph{Joint distribution of correlation endpoints.} For a starting point $s\bmod N$, the correlation at lag $1\le h<n$ is the interval sum with endpoints
\begin{equation}\label{eq:correlation-endpoints}
 x_h=\frac{s+\log_g(1+g^h)}N,\qquad
 y_h=\frac{s+n+\log_g(1+g^{-h})}N\pmod1.
\end{equation}
Here $\log_g$ denotes the discrete logarithm modulo $N$. Then $y_h-x_h=(n-h)/N\pmod1$. Each coordinate is injective as a function of $1\le h<N$. The measures $N^{-1}\sum_{h=1}^{N-1}\delta_{(x_h,y_h)}$ converge weakly to uniform measure on $\T^2$, uniformly in the sense of arbitrary choices of $s,n,g$ along $q\to\infty$. For fixed integer frequencies $(a,b)\ne(0,0)$ their Fourier coefficient, up to a unit factor and a possible conjugation, is
\[
 \frac1N\sum_{t\ne0,1}\chi^{a+b}(1+t)\chi^{-b}(t),
 \qquad \chi(g)=e(1/N).
\]
If both characters were trivial, then $a+b\equiv -b\equiv0\pmod N$, hence $a\equiv b\equiv0\pmod N$. For fixed $(a,b)\ne(0,0)$ and sufficiently large $N$, this is impossible. By the standard Jacobi sum identities~\cite[Section~2.1]{BEW}, this sum has modulus at most $\sqrt q/N$ after normalization: if one character or their product is trivial the unnormalized sum has modulus at most one, and otherwise the quotient formula for Gauss sums gives modulus $\sqrt q$. The Fourier criterion for weak convergence proves the assertion.

Restricting to $1\le h<n$ gives weak convergence to area measure restricted to
\[
 D_\alpha=\{(x,y)\in\T^2:0<(y-x\bmod1)<\alpha\}.
\]
The moving strip boundary causes no error in the limit, as its limiting boundary has zero area. At each such pair the normalized correlation is
\[
 p_g(Ny_h)-p_g(Nx_h)+O(q^{-1/2}).
\]
Along the subsequence chosen above, the distribution of these values (with mass $1/N$ per lag) converges weakly to the pushforward of area measure on $D_\alpha$ under $(x,y)\mapsto f_z(y)-f_z(x)$. To verify this, test against bounded Lipschitz functions. Replace the two copies of $p_g$ by their fixed Fourier truncations. Injectivity of each coordinate and the discrete mean-square bound give an error $O(M^{-1/2})$ by Cauchy--Schwarz. The same error estimate holds on the limiting strip for $f_z$ by ordinary Parseval. For the fixed truncations the joint equidistribution just proved applies, and finally $M$ tends to infinity.

\emph{Lower bound.} The essential supremum of the absolute difference on $D_\alpha$ is $V_\alpha(f_z)\ge\kappa_\alpha$. Any finite threshold strictly below it is exceeded on a set of positive area. The open-set inequality for the preceding weak convergence therefore bounds the lower limit of the maximum normalized absolute correlation by $V_\alpha(f_z)$. This applies to any subsequence of minimizing primitive elements and starting points, by taking a further phase-convergent subsequence. It proves the claimed lower bound.

If $\alpha\ge1/2$, the strip and its transpose cover the square up to null sets, and the absolute difference is symmetric. Thus $V_\alpha(f)=\mathcal O(f)$ for all measurable $f$, yielding $\kappa_\alpha=\kappa$. Take $n=N$ for a lower bound on $\min_g A_q(g)$, since every truncation correlation is an interval sum. Its matching upper bound follows from Corollary~\ref{cor:positive}.
\end{proof}

If one uses the least power $q$ of two with $q\ge n+1$, the exact limsup is $\sqrt2\,\kappa>1$ within that construction, even with optimization over primitive elements and starting points. Indeed $n/N\ge1/2$ for these choices, up to the limiting endpoint, and the factor $\sqrt{q/n}$ has upper limit $\sqrt2$ (take $n=2^{m-1}$, $q=2^m$). Theorem~\ref{thm:truncation} on subsequences establishes the assertion.

\begin{proposition}\label{prop:local-lower}
For $0<\alpha\le1/2$, one has
\[
 \kappa_\alpha^2\ge\alpha-\frac34\alpha^2.
\]
\end{proposition}
\begin{proof}
Fix an admissible $f=f_z$ and write $K=V_\alpha(f)$, assuming $K<\infty$ (otherwise the bound is immediate). By Lemma~\ref{lem:bounded-local}, $f$ is bounded and increments at every fixed $0\le t\le\alpha$ have essential sup norm at most $K$. Put
\begin{align*}
 X(x)&=f(x+\alpha/2)-f(x),\\
 Y(x)&=f(x+1/2+\alpha/2)-f(x+1/2).
\end{align*}
By~\eqref{eq:identities}, $X+Y=f(2x+\alpha)-f(2x)$ almost everywhere. Thus $|X|,|Y|,|X+Y|\le K$ almost everywhere. The maximum of the convex quadratic $X^2+Y^2+(X+Y)^2$ on this hexagon is $2K^2$, attained at its vertices (the assertion is immediate if $K=0$). Integrating and applying~\eqref{eq:increments}, using that doubling preserves Haar measure, gives
\[
 2K^2\ge 2\frac\alpha2\left(1-\frac\alpha2\right)+\alpha(1-\alpha)
 =2\alpha-\frac32\alpha^2.
\]
Minimize over the phase space using Theorem~\ref{thm:variational}.
\end{proof}

\begin{theorem}\label{thm:short-endpoint}
The local endpoint satisfies
\[
 \lim_{\alpha\downarrow0}\frac{\kappa_\alpha}{\sqrt\alpha}=1.
\]
\end{theorem}
\begin{proof}
Proposition~\ref{prop:local-lower} gives $\kappa_\alpha/\sqrt\alpha\ge\sqrt{1-3\alpha/4}$ for $0<\alpha\le1/2$.

For an upper bound choose a prime $p\equiv1\pmod8$. Define periodic phases of period $p$ by $a_0=1$ and $a_k=(k/p)$ for $k\not\equiv0\pmod p$, where $(k/p)$ is the Legendre symbol. The conditions $(2/p)=(-1/p)=1$ make the assignment admissible. In~\eqref{eq:periodic-phase}, the function has slope $-1$ between grid points. Its jump at $x=-j/p\pmod1$ is $c_j$, where
\[
 c_0=1/p,\qquad c_j=p^{-1}\left(1+\sum_{k=1}^{p-1}(k/p)e(-kj/p)\right).
\]
The quadratic Gauss sum~\cite[Sections~1.1 and~1.3]{BEW} has modulus $\sqrt p$ for $j\ne0$, so $|c_j|\le p^{-1/2}+p^{-1}$. Any interval of length strictly below $\alpha\le1/p$ crosses at most one jump. The contribution of the linear part has modulus at most $\alpha$. Hence Theorem~\ref{thm:variational} gives
\begin{equation}\label{eq:local-upper}
 \kappa_\alpha\le V_\alpha(f_a)\le p^{-1/2}+p^{-1}+\alpha.
\end{equation}
The prime number theorem in the fixed arithmetic progression $1\pmod8$~\cite[Ch.~20]{Davenport} implies that the largest such prime $p\le1/\alpha$ satisfies $p\alpha\to1$ as $\alpha\downarrow0$. In fact for each fixed $\tau>0$ the interval $((1-\tau)X,X]$ contains a prime in that progression for all sufficiently large $X$. Dividing~\eqref{eq:local-upper} and the lower bound by $\sqrt\alpha$ proves the theorem.
\end{proof}

\begin{proof}[Completion of Theorem~\ref{thm:endpoints} and preliminary all-length bounds]
The endpoint inequalities follow from Propositions~\ref{prop:strict-lower} and~\ref{prop:periodic-bounds}; the convergence statements are Theorems~\ref{thm:truncation} and~\ref{thm:short-endpoint}, and the positive-proportion statement is Corollary~\ref{cor:positive}.

For the all-length upper bound fix $\varepsilon>0$. By Theorem~\ref{thm:short-endpoint}, choose a sufficiently small fixed $a\in(0,1)$ such that $\kappa_\alpha/\sqrt\alpha\le1+\varepsilon$ for every $0<\alpha\le a$. For each $n$ choose the least power $q=2^m$ with $N=q-1\ge n/a$. Along any sequence of lengths tending to infinity, pass to a subsequence on which $n/N\to\alpha\in[a/2,a]$. Theorem~\ref{thm:truncation} and $b(n)\le M_q(n)$ then yield
\[
 \limsup\frac{b(n)}{\sqrt n}\le\frac{\kappa_\alpha}{\sqrt\alpha}\le1+\varepsilon
\]
along this subsequence. Applying the same argument to any putative violating subsequence gives the bound for the full upper limit. Let $\varepsilon\downarrow0$. This order of limits first fixes the relative truncation lengths away from zero before passing to large fields; it requires no uniform limit theorem for a truncation ratio tending to zero with $q$. Finally, for $n=N$, Theorem~\ref{thm:truncation} gives the upper-limit bound $\kappa<0.810883$.
\end{proof}

\section{Modulation and the improved all-length bound}\label{sec:modulation-all}
\subsection{An extension beyond one period}\label{sec:splice}
\begin{theorem}\label{thm:splice}
For every $\kappa<c_0<1$ there exists $\eta>0$ such that for all sufficiently large $N=2^m-1$ and all integers $N\le n\le(1+\eta)N$, one has $b(n)\le c_0\sqrt n$.
\end{theorem}
\begin{proof}
Choose $\kappa<c_1<c_0$ and a continuous support point $f$ of the law of $F$ with $\operatorname{osc}f<c_1$. For every fixed $\epsilon>0$, the functional limit gives, for all sufficiently large $q$, a primitive $g$ such that $\|Q_g-f\|_\infty<\epsilon$. For $n=N+s$ with $0\le s\le\eta N$, define
\[
 a_i=\begin{cases}s_g(i),&0\le i<N,\\(-1)^i s_g(i),&N\le i<n.\end{cases}
\]
Take $\eta<1$. At lag $h\ne N$, set $c=1+g^h\ne0$. Split the correlation into pairs inside the first part, inside the second part, and crossing the boundary. The first contribution has modulus at most $\sqrt q\,\operatorname{osc}Q_g+1$. The second is, up to a constant sign $(-1)^h$, an interval sum of at most $s$ terms, so is bounded by $\sqrt q\,\omega_{Q_g}(s/N)+1$. The crossing contribution is, up to a constant sign, a sum of $(-1)^i\psi(cg^i)$ over a consecutive set of at most $s$ indices. The even indices $i=2j$ and the odd indices $i=2j+1$ give respectively $\psi(\sqrt c\,g^j)$ and $\psi(\sqrt{cg}\,g^j)$ before the alternating sign. Both are interval sums of the same maximal-length sequence, each of length at most $\lceil s/2\rceil$. Thus the crossing contribution has modulus at most $2\sqrt q\,\omega_{Q_g}((s+1)/(2N))+2$. At the resonant lag $h=N$ all pairs cross the boundary and their products are alternating signs; the modulus is at most one.

Using $\omega_{Q_g}(t)\le\omega_f(t)+2\epsilon$ and $\operatorname{osc}Q_g\le\operatorname{osc}f+2\epsilon$, choose $\eta>0$ so small that $\operatorname{osc}f+3\omega_f(2\eta)<c_0$, then choose $\epsilon$ small enough to preserve a strict margin. Because $q/N\to1$, all correlation bounds are at most $c_0\sqrt n$ for all sufficiently large $N$, uniformly in $s$ in the stated range. The same $g$ works for all such lengths.

\end{proof}

\subsection{Negaperiodic modulation and the improved all-length bound}\label{sec:negaperiodic}
To extend the range of lengths further, we use period-four negaperiodic sign modulation (see~\cite[Section 2]{JKS}). The key step is to bound ordinary and alternating interval sums for the same primitive element.
For $f\in L^2(\T)$ write $\Delta f(x)=f(x)-f(x+1/2)$.

\begin{lemma}\label{lem:simultaneous}
For every $\varepsilon>0$ and every sufficiently large $q=2^m$, there is a primitive element $g$ such that
\[
 \operatorname{osc}Q_g<1+\varepsilon,\qquad
 \operatorname{osc}(\Delta Q_g)<1+\varepsilon.
\]
\end{lemma}
\begin{proof}
For a bounded admissible $f=f_z$ with $R_0=\mathcal O(f)$, let $A=L^{-1}\sum_{l=J}^{J+L-1}K_{2^l}*f$. For every $\gamma>0$ and all sufficiently large $q$, some primitive $g$ satisfies
\begin{equation}\label{eq:smooth-transfer}
 \|Q_g-A\|_\infty<R_0/L+35\,2^{-J/6}+\gamma.
\end{equation}
By~\eqref{eq:smooth-phase} and~\eqref{eq:explicit-rounding}, the absolutely continuous modified phase law gives positive probability to the open ball about $A$ of radius $R_0/L+35\,2^{-J/6}+\gamma/2$. The original law also gives this ball positive probability. The functional limit theorem and the open-set inequality give~\eqref{eq:smooth-transfer}.

Take all odd phases equal to $1$, so $f=B=1/2-\{x\}$ almost everywhere. The function $\Delta B$ takes the two values $1/2,-1/2$ on complementary half-periods. Both essential oscillations are $1$. Positivity of the Fej\'er kernels, and their commutation with $\Delta$, give $\operatorname{osc} A\le1$ and $\operatorname{osc}(\Delta A)\le1$. Oscillation and oscillation after $\Delta$ are respectively $2$- and $4$-Lipschitz in the uniform norm. Taking $J,L$ large and $\gamma$ small in~\eqref{eq:smooth-transfer} proves the simultaneous assertion.
\end{proof}

\begin{theorem}\label{thm:negaperiodic-upper}
Put $u_i=(-1)^{i(i-1)/2}$ and $a_i=u_i s_g(i)$, where $s_g(i)=\psi(g^i)$. For every sufficiently large $q$ one can choose a single primitive element $g$ such that, uniformly for all $2\le n\le2N$,
\[
 \PSL((a_i)_{0\le i<n})\le (1+o(1))\sqrt q.
\]
Here the $o(1)$ tends to zero as $q\to\infty$.
\end{theorem}
\begin{proof}
The identities
\begin{equation}\label{eq:modulation-shift}
 u_i u_{i+h}=u_h(-1)^{ih},\qquad
 s_g(i)s_g(i+h)=\psi((1+g^h)g^i)
\end{equation}
hold for all nonnegative indices. If $h=N$, the finite-field factor is identically one and $h$ is odd, so $|C_a(N)|\le1$. No other nonzero resonant lag occurs for $n\le2N$.
For $h\ne N$, put $c=1+g^h\ne0$. If $h$ is even, the correlation is, up to sign, an interval sum of $s_g$, of length at most $2N$. Periodicity of $Q_g$ and its centered difference formula give the bound $\sqrt q\,\operatorname{osc}Q_g+2$, even for intervals longer than a period.

If $h$ is odd, set $K=\lfloor(n-h)/2\rfloor$, $d_2=(N+1)/2$ and $j_0=\log_g(c^{1/2})$. Pair the even and odd indices, leaving at most one term. By trace invariance under squaring, and $g^{d_2}=\sqrt g$, the paired sum, up to the sign $u_h$, is exactly
\[
 \sum_{j=0}^{K-1}\{s_g(j_0+j)-s_g(j_0+d_2+j)\}.
\]
The centering terms cancel. Dividing by $\sqrt q$ gives an increment of $Q_g(x)-Q_g(x+d_2/N)$ of length $K/N$ on the grid. Since $d_2/N=1/2+1/(2N)$ and the piecewise linear path $Q_g$ is Lipschitz with constant at most $(N+1)/\sqrt q$, replacing the shift by $1/2$ costs $O(q^{-1/2})$ in the normalized increment. The odd correlations are therefore bounded by $\sqrt q\,\operatorname{osc}(\Delta Q_g)+O(1)$. Lemma~\ref{lem:simultaneous} applies to both bounds with the same $g$. For each fixed $\varepsilon$ the resulting estimate holds for all sufficiently large $q$ and all the stated lengths; choosing a minimizing $g$ for the maximum over these lengths gives the claimed uniform $o(1)$.
\end{proof}

\begin{proof}[Improved asymptotic bounds in Theorem~\ref{thm:main}]
Use the period-$31$ phases of Proposition~\ref{prop:periodic-bounds} in~\eqref{eq:smooth-transfer}, with $J=84$, $L=48$. Their oscillation $R_0<0.810883$ gives
\[
 R_0/48+35\,2^{-14}<0.020.
\]
Choose $\gamma>0$ within this strict margin. The polynomial $A$ has degree less than $2^{131}$ and each nonzero Fourier coefficient has modulus at most $1/(2\pi|k|)$. Hence $\|A'\|_\infty\le2^{132}$. For $\eta=2^{-144}$, the primitive element from~\eqref{eq:smooth-transfer} satisfies
\[
 \operatorname{osc}Q_g<0.851,\qquad
 \omega_{Q_g}(2\eta)<0.040+2^{-11}.
\]
Use the two-part sequence in Theorem~\ref{thm:splice} with $0\le s=n-N\le\eta N$. For all sufficiently large $N$, the bounds there give
\begin{align*}
 \PSL(a)&\le[0.851+3(0.040+2^{-11})]\sqrt q+4\\
 &<0.98\sqrt n.
\end{align*}
The resonant lag is bounded by one. For $(1+\eta)N<n\le2N$, Theorem~\ref{thm:negaperiodic-upper} gives a normalized upper bound $(1+o(1))(1+\eta)^{-1/2}$, possibly with a different primitive element. The next period is $2N+1$, so these ranges cover every sufficiently large integer length. Taking upper limits gives the all-length constant $(1+2^{-144})^{-1/2}$. In particular, since $(1+\eta)^{-1/2}\le1-\eta/4$ for $0<\eta\le1$, the bound $b(n)\le(1-2^{-147})\sqrt n$ holds for all sufficiently large $n$.

Finally append an arbitrary sign to the length-$2N$ sequence of Theorem~\ref{thm:negaperiodic-upper}. Each old correlation changes by at most one and the new lag has modulus one. Since $2N+1=2^{m+1}-1$ and $q/(2N+1)\to1/2$, the second bound in~\eqref{eq:asymptotic} follows. The same argument allows $o(\sqrt N)$ additional signs beyond $2N$.
\end{proof}

\section{Sharpness within modulated families}\label{sec:modulated-lower}
\begin{theorem}\label{thm:negaperiodic-optimal}
For $N\le n\le2N$ let $\mathcal M_q(n)$ be the minimum PSL of $(u_i s_g(s+i))_{0\le i<n}$ over primitive $g$ and $s\bmod N$, with $u_i$ as above. If $n/N\to R\in[1,2]$, then
\[
 \frac{\mathcal M_q(n)}{\sqrt q}\longrightarrow1,
 \qquad \frac{\mathcal M_q(n)}{\sqrt n}\longrightarrow R^{-1/2}.
\]
Allowing cyclic shifts of the period-four signs does not change the conclusion.
\end{theorem}
\begin{proof}
The upper bound is Theorem~\ref{thm:negaperiodic-upper}. For the lower bound, take an arbitrary sequence of primitive elements and starting phases, and pass to a subsequence on which the fixed Fourier coefficients in~\eqref{eq:discrete-fourier} converge to an admissible $f=f_z$. For $h=2j+1$, use the pairing in Theorem~\ref{thm:negaperiodic-upper}. Apart from the resonant point, the normalized absolute correlation differs by $O(q^{-1/2})$ from the absolute increment of $\Delta Q_g$ starting at grid index
\[
 b+\log_g(1+g^{j+d_2}),\qquad b=sd_2\pmod N,
\]
with length in grid units $\lfloor(n-1)/2\rfloor-j$. A shift of the sign modulation changes $u_i u_{i+h}$ by a constant sign, so has no effect on absolute correlations.

As $j$ runs through a full residue system modulo $N$, excluding the one point where the logarithm is undefined, the pair consisting of $j/N$ and the normalized starting index is equidistributed on $\T^2$. Its Fourier coefficient at fixed $(k,l)\ne(0,0)$ is, up to a unit factor, the normalized Jacobi sum $N^{-1}\sum_{v\ne0,1}\chi^k(v)\chi^l(1+v)$, with $\chi(g)=e(1/N)$. Its modulus is at most $\sqrt q/N$ for sufficiently large $q$. Restricting $j$ to $0\le j<\lfloor(n-1)/2\rfloor$ and transforming to the increment length gives area measure on $x\in\T$, $0<t<R/2$. The missing endpoints, resonance, and moving boundary have vanishing mass. Both endpoint indices are injective in $j$, since the ending index has logarithmic part $\log_g(1+g^{-j-d_2})$ up to an additive constant.

By~\eqref{eq:discrete-fourier}, the mean-square tail of $p_g$ beyond frequency $H$ is $O(1/H)$ uniformly in $g$. Injectivity permits this estimate at each endpoint, including after the fixed grid shift by $d_2$. For finite Fourier truncations the stated equidistribution applies directly, and replacing $d_2/N$ by $1/2$ in these polynomials costs $o(1)$. The truncation error against bounded Lipschitz tests is $O(H^{-1/2})$ by Cauchy--Schwarz, both on the grid and in the limit. Letting $H\to\infty$, the absolute normalized correlations converge, as finite measures of mass $1/N$ per lag, to the image of area measure on that strip under $(x,t)\mapsto|\Delta f(x+t)-\Delta f(x)|$.

Because $R/2\ge1/2$, the strip and its transpose cover the square up to null sets. The open-set inequality bounds the lower limit of the maximum by $\mathcal O(\Delta f)$. This also holds if that oscillation is infinite. The function $\Delta f$ is antiperiodic under translation by $1/2$, and~\eqref{eq:increments} gives $\|\Delta f\|_2^2=1/4$. Thus $\mathcal O(\Delta f)=2\|\Delta f\|_\infty\ge1$. Applying the argument to a minimizing subsequence proves the lower bound.
\end{proof}

\begin{figure}[tbp]
\centering
\includegraphics[width=0.95\linewidth]{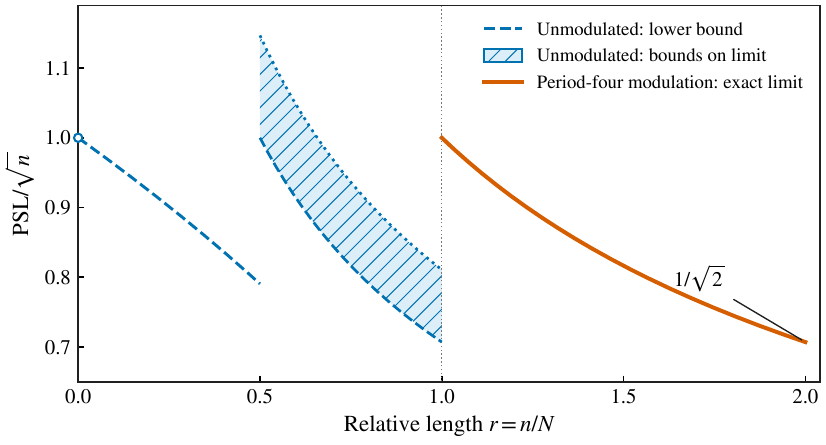}
\caption{Asymptotic normalized PSL within the unmodulated and period-four modulated families, with $r=n/N$. Dashed lines and the hatched band give lower bounds and bounds on $\kappa_r/\sqrt r$, respectively; the open circle marks its limit at $r=0$. The solid curve gives the exact modulated limit $r^{-1/2}$ for $1\le r\le2$.}
\label{fig:asymptotic-constants}
\end{figure}

The bounds on $\kappa_r/\sqrt r$ and the exact modulated limit are shown in Figure~\ref{fig:asymptotic-constants}.

\begin{theorem}\label{thm:fixed-period-barrier}
Fix a power of two $d$, a $d$-periodic sign sequence $v_i$, and a real $R\ge2$. Consider $a_i=v_i s_g(s+i)$ for $0\le i<n$ with $n/N\to R$. Along any subsequence on which $\PSL(a)=O(\sqrt n)$, the integer $H=\lceil R\rceil$ satisfies $H\le d$, and
\begin{equation}\label{eq:fixed-period-barrier}
 \liminf\frac{\PSL(a)}{\sqrt n}\ge
 \sqrt{\frac{\lfloor H^2/4\rfloor}{RH}}.
\end{equation}
\end{theorem}
\begin{proof}
Write $\rho_k=d^{-1}\sum_{i\bmod d}v_i v_{i+k}$. For sufficiently large $m$, $N\equiv-1\pmod d$. At lag $jN$ for $1\le j<R$ the finite-field factor is identically one, so the correlation equals $(n-jN)\rho_j+O(d)$ (using $\rho_{-j}=\rho_j$). Consequently $\rho_1=\cdots=\rho_{H-1}=0$. The first $H$ cyclic shifts of $v$ form an orthonormal system in the $d$-dimensional space with normalized inner product. This proves $H\le d$. Bessel's inequality applied to every cyclic shift and then averaged gives
\begin{equation}\label{eq:bessel-period}
 d^{-1}\sum_{b\bmod d}\rho_b^2\le1/H.
\end{equation}

For each $b\in\{0,\ldots,d-1\}$ write a nonresonant lag as $h=dj+b$ and set $e_d=(N+1)/d$, so $de_d\equiv1\pmod N$. Decompose the summation index as $i=dk+r$, $0\le r<d$. By invariance of trace under raising to the $d$th power, the $r$th interval has starting index
\[
 se_d+\log_g(1+g^{j+be_d})+re_d,
\]
and length $\lfloor(n-b)/d\rfloor-j$ or one larger. Its weight is $v_r v_{r+b}$. For fixed $d,R$ the total error from endpoints and centering, after normalization, is $O_{d,R}(q^{-1/2})$.

Take a phase-convergent subsequence as in the previous theorem. Since $R/d\le1$, for a fixed residue $b$ the same Jacobi sum argument for $j$ (with $d_2$ replaced by $be_d$) gives the limiting strip $x\in\T$, $0<t<R/d$. Endpoints are injective on each period of $j$; if $n/d>N$ by $o(N)$, discard the excess $o(N)$ indices to obtain the same limiting strip. The finitely many resonances and boundary indices have vanishing mass. The discrete Parseval estimate applies to all $d$ translated endpoints, and the fixed-frequency polynomials converge with $re_d/N\to r/d$. Thus the lower limit of $\PSL(a)/\sqrt q$ is at least, for every $b$,
\begin{equation}\label{eq:modulated-increments}
 \operatorname*{ess\,sup}_{x\in\T,\,0<t<R/d}
 |G_b(x+t)-G_b(x)|,\qquad
 G_b(x)=\sum_{r=0}^{d-1}v_r v_{r+b}f_z(x+r/d).
\end{equation}
The justification by bounded Lipschitz tests and the open-set inequality is exactly as in Theorem~\ref{thm:negaperiodic-optimal}, with a fixed finite number of translated terms.

For an integer $1\le\ell<R$, the bound in~\eqref{eq:modulated-increments} is at least the $L^2$ norm of the increment at $t=\ell/d$, by continuity of translations in $L^2$. Its squared norm depends only on the moduli of the Fourier coefficients of $f_z$. We may therefore compute it with $f_z=B$: the increment of $B$ is an interval indicator of length $\ell/d$ minus $\ell/d$. The squared norm is
\[
 \frac1d\sum_{i\bmod d}
 \left(\sum_{r=i}^{i+\ell-1}v_r v_{r+b}-\ell\rho_b\right)^2.
\]
Average over $b$. The uncentered square has average $\ell+2\sum_{k=1}^{\ell-1}(\ell-k)\rho_k^2=\ell$, since $\ell<H$. The centering subtracts $\ell^2 d^{-1}\sum_b\rho_b^2\le\ell^2/H$ by~\eqref{eq:bessel-period}. Hence some residue gives a squared norm at least $\ell(1-\ell/H)$. Choose $\ell=\lfloor H/2\rfloor<R$ and use $n/q\to R$. Applying this to a subsequence attaining the lower limit proves~\eqref{eq:fixed-period-barrier}.
\end{proof}

The bound in~\eqref{eq:fixed-period-barrier} tends to $1/2$ as $R\to\infty$ (with $d\ge\lceil R\rceil$), in the order of limits in which $d,R$ are fixed before $q\to\infty$.

\section{A super-square-root lower bound for Legendre sequences}\label{sec:legendre}
\subsection{An exact Fourier expansion}
Fix an odd prime $p$, write $e_p(x)=\exp(2\pi ix/p)$, and define the normalized Kloosterman sums and their dilates by
\[
 K(u)=p^{-1/2}\sum_{v\in\F_p^\times}e_p(v+u/v),\qquad
 T_k(j)=K((kj/2)^2).
\]
The division by $2$ inside $K$ is in $\F_p$. We consider even lags $2j$, where $1\le j\le(p-1)/2$. Before replacing the zero of the quadratic character by a sign, the correlation at this lag is
\[
 S_r(j)=\sum_{i=0}^{p-2j-1}\chi(r+i)\chi(r+i+2j).
\]
Replacing the zero changes this sum by at most $2$, uniformly in $r$ and $j$.

With $z=r+i+j$, the summand becomes $\chi(z^2-j^2)$. For $k\ne0$ in $\F_p$, counting the solutions of $w^2=z^2-j^2$ gives
\begin{align*}
 \sum_{z\in\F_p}\chi(z^2-j^2)e_p(kz)
 &=\sum_{u\in\F_p^\times}e_p\bigl(k(u+j^2/u)/2\bigr)\\
 &=\sqrt p\,T_k(j).
\end{align*}
Indeed, $u=z+w$ is nonzero and $z=(u+j^2/u)/2$; the term $\sum_z e_p(kz)$ vanishes. For $k=0$ the complete sum equals $-1$, since the conic has $p-1$ points. The nonzero Fourier coefficients are real and even in $k$. The interval of $z$ has length $p-2j$ and center $r+(p-1)/2$, which is independent of $j$. Fourier inversion and the finite geometric sum give
\begin{equation}\label{eq:leg-fourier}
 \frac{S_r(j)}{\sqrt p}=-\frac{p-2j}{p\sqrt p}
 -2\sum_{k=1}^{(p-1)/2}d_k\cos(2\pi ku_r)\sin(2\pi kj/p)T_k(j),
\end{equation}
where
\[
 d_k=\frac1{p\sin(\pi k/p)},\qquad u_r=\frac{r-1/2}{p},\qquad
 \frac1{\pi k}\le d_k\le\frac1{2k}.
\]
Here the factor $(-1)^k$ from the center combines with $\sin(\pi k-2\pi kj/p)$ to give the same negative sign for each frequency.

\subsection{Mixed trace estimates with growing numbers of factors}
Let $1\le H<(p-1)/2$, choose signs $\sigma_1,\ldots,\sigma_H$, and put
\[
 W(j)=\prod_{h=1}^H(1+\sigma_h T_h(j)/2),\qquad
 \mu_k=\begin{cases}\sigma_k/2,&k\le H,\\0,&k>H.\end{cases}
\]
The Weil bound $|K(u)|\le2$ for $u\ne0$ gives $W(j)\ge0$ for $j\ne0$.
\begin{lemma}\label{lem:leg-mixed}
Uniformly in the signs, $H$, $1\le k\le(p-1)/2$, and $a\in\F_p$,
\begin{align}
 \left|\sum_{j\in\F_p^\times}(W(j)-1)e_p(aj)\right|&\ll 2^H\sqrt p,\label{eq:leg-mix1}\\
 \left|\sum_{j\in\F_p^\times}(W(j)T_k(j)-\mu_k)e_p(aj)\right|&\ll 2^H\sqrt p.\label{eq:leg-mix2}
\end{align}
\end{lemma}
\begin{proof}
Fix an auxiliary prime $\ell\ne p$ and a complex realization of the trace values. We use the normalized rank-two Kloosterman sheaf, whose trace is $-K$, which is pure of weight zero and has determinant one (before normalization the determinant is the Tate twist $\overline{\mathbb Q}_\ell(-1)$). Its geometric monodromy is $\mathrm{SL}_2$. These properties are classical Deligne--Katz results; see Katz~\cite[Chapter~11]{KatzGKM} for geometric monodromy and Fu and Wan~\cite[Section~1, Theorem~1.1 and Lemma~1.2]{FuWan} for the local description at infinity. Write $\mathcal K_k$ for its pullback by $j\mapsto(kj/2)^2$ on $\Gm$. Since the map is finite \`etale of degree two and the geometric monodromy group is connected, $\mathcal K_k$ has geometric monodromy $\mathrm{SL}_2$. It is tame at zero. The local description after the square pullback shows that its restriction to wild inertia at infinity is the direct sum of the two Artin--Schreier characters with linear arguments $kj$ and $-kj$. In particular all upper breaks are at most one.

We verify geometric independence of these pullbacks. For distinct $k,l$ in $[1,(p-1)/2]$, the sets $\{k,-k\}$ and $\{l,-l\}$ in $\F_p$ differ. A geometric isomorphism up to rank-one twist would, by comparing determinants, require a twist of order dividing two. Since $p$ is odd, this twist is trivial on wild inertia. But the two sets of wild characters at infinity are distinct: an Artin--Schreier character with nonzero linear coefficient has break one, so distinct coefficients give distinct characters. Thus no such isomorphism exists, also after dualizing, since the representations are self-dual. The Goursat--Kolchin--Ribet criterion (see~\cite{FKM}) implies that the joint geometric monodromy for any set of distinct indices is the product of the corresponding copies of $\mathrm{SL}_2$.

Expand the products in~\eqref{eq:leg-mix1} and~\eqref{eq:leg-mix2}. A nonempty product of distinct $T_h$ is, up to sign, the trace of a tensor product of standard representations with no geometric invariant. In the second expansion there can be one repeated index, which occurs twice; its tensor square decomposes as $\operatorname{Sym}^2\oplus\mathbf 1$. The invariant summand is the arithmetically trivial sheaf because the normalized determinant is one. It contributes a constant only when there are no other factors. The constants in the two expansions are therefore exactly $1$ and $\mu_k$. All remaining summands have no geometric invariants or coinvariants, even after tensoring by the rank-one additive sheaf with trace $e_p(aj)$: each nontrivial irreducible geometric representation of the product of $\mathrm{SL}_2$ groups has dimension greater than one and has no rank-one subquotient.

For any remaining summand $\mathcal H$ of rank $R$, including the additive twist, the sheaf is lisse on $\Gm$, tame at zero, pure of weight zero, and has upper breaks at infinity at most one. The latter bound follows because the ramification groups of upper index greater than one act trivially on each factor and hence on every tensor product and subquotient. We have $H_c^0=H_c^2=0$ on $\Gm$ over $\overline{\F}_p$. The Grothendieck--Ogg--Shafarevich formula yields $\dim H_c^1=\Swan_\infty(\mathcal H)\le R$. The trace formula and Deligne's weight bound~\cite{DeligneWeilII} bound the corresponding complete sum by $R\sqrt p$.

In the expansion of $W$ the sum of ranks weighted by the absolute values of the coefficients is at most $(1+2/2)^H=2^H$. In the expansion of $WT_k$ it is at most $2^{H+1}$; decomposing the repeated factor preserves this rank budget. Thus the bounds hold with absolute constants, including when $H$ grows with $p$, since the conductor bound is linear in the rank for every summand.
\end{proof}

For an integer interval $J\subset[1,(p-1)/2]$, the sum of absolute values of the normalized discrete Fourier coefficients of $\mathbf1_J$ is $O(\log p)$: the geometric-sum bound at frequency $a\ne0$ is $O(1/\min(a,p-a))$ for $1\le a<p$. Completing the interval using Lemma~\ref{lem:leg-mixed}, including the two additive twists arising from the sine, gives
\begin{align}
 \sum_{j\in J}W(j)&=|J|+O(2^H\sqrt p\log p),\label{eq:leg-wmass}\\
 \sum_{j\in J}(W(j)T_k(j)-\mu_k)\sin(2\pi kj/p)
 &=O(2^H\sqrt p\log p),\label{eq:leg-wsin}
\end{align}
uniformly in $k$ and in the chosen interval.

\subsection{Alignment of low frequencies uniformly in the rotation}
\begin{proof}[Proof of Theorem~\ref{thm:legendre}]
For fixed $r$, define
\[
 L_r(t)=\sum_{k\le H}d_k|\cos(2\pi ku_r)\sin(2\pi kt)|,
 \qquad 0\le t\le1/2.
\]
The average of $|\sin(2\pi kt)|$ on this interval is $2/\pi$. Since $|\cos\theta|+|\cos2\theta|\ge1/2$, summation over $k\le H/2$ with weights $1/k$ gives
\[
 \sum_{k\le H}\frac{|\cos(2\pi ku_r)|}{k}
 \ge\frac16\sum_{k\le H/2}\frac1k.
\]
The sum of the two weighted cosine terms on the left before rearrangement is at most three times the full harmonic-weighted sum. With the lower bound on $d_k$, there exists $t_0\in[0,1/2]$ with $L_r(t_0)\ge c_0\log H$, for an absolute $c_0>0$ and sufficiently large $H$.

Choose $\sigma_k=-\operatorname{sgn}(\cos(2\pi ku_r)\sin(2\pi kt_0))$ for $k\le H$, with either sign allowed for a zero, and set
\[
 V_r(t)=-\sum_{k\le H}d_k\sigma_k\cos(2\pi ku_r)\sin(2\pi kt).
\]
Then $V_r(t_0)=L_r(t_0)$ and $|V_r'(t)|\le\pi H$. Take an interval $I\subset[0,1/2]$ of length $H^{-2}$ containing $t_0$, and let $J$ consist of the integers $1\le j\le(p-1)/2$ for which $j/p\in I$. We have $|J|=pH^{-2}+O(1)$ and
\[
 V_r(j/p)\ge c_0\log H-\pi/H\qquad(j\in J).
\]
Multiply~\eqref{eq:leg-fourier} by $W(j)$ and sum over $J$. Using~\eqref{eq:leg-wsin}, $\sum_{k\le(p-1)/2}d_k=O(\log p)$, and the definition of $\mu_k$, we obtain
\begin{align*}
 \sum_{j\in J}W(j)\frac{S_r(j)}{\sqrt p}
 &=\sum_{j\in J}V_r(j/p)\\
 &\quad+O\left(2^H\sqrt p(\log p)^2
       +p^{-1/2}\sum_{j\in J}W(j)\right).
\end{align*}
Choose $H=\lfloor (\log_2 p)/8\rfloor$. The first error is $o(|J|)$ since $2^H\le p^{1/8}$ and $|J|\asymp p/(\log p)^2$. By~\eqref{eq:leg-wmass}, $\sum_{j\in J}W(j)=(1+o(1))|J|$. Since every weight is nonnegative, some $j\in J$ satisfies $S_r(j)/\sqrt p\ge c_1\log\log p$ for an absolute $c_1>0$ and all sufficiently large $p$. All the estimates are uniform in $r$. Restoring the sign at zero costs at most $2$ in the correlation, so decreasing the absolute constant proves the claimed PSL lower bound for either choice of sign.
\end{proof}

\section{Extreme values for independent random sequences}\label{sec:random-extremes}
Theorem~\ref{thm:random-extremes} extends to independent, not necessarily identically distributed, real inputs.

\begin{theorem}[Independent real inputs]\label{thm:random-general}
Let $X_1,X_2,\ldots$ be independent real random variables satisfying $\E X_i=0$, $\E X_i^2=1$, and, for some $K_0>0$,
\[
 \sup_{i\ge1}\E\exp(|X_i|/K_0)\le2.
\]
Define $C_h$, $M_n$, $H_n$ and $a_n$ as in Theorem~\ref{thm:random-extremes}. Then the joint convergence~\eqref{eq:random-joint} holds, with independent standard Gumbel and mean-one exponential limits. The limit is unchanged by the choice of maximizing lag in the case of ties.
\end{theorem}

\subsection{Simultaneous Gaussian approximation}
Write $m_h=n-h$ and $D_n=\{1\le h<n:m_h\ge n^{1/3}\}$. Define the symmetric $n\times n$ matrix $B_h$ by
\[
 B_h(i,j)=\frac{\mathbf1_{\{|i-j|=h\}}}{2\sqrt{m_h}}.
\]
For $X=(X_1,\ldots,X_n)^{\mathsf T}$, we have $Q_h=X^{\mathsf T}B_hX=C_h/\sqrt{m_h}$. Independence, centering and unit variance give
\[
 \E Q_h=0,\qquad \E Q_h Q_k=\mathbf1_{\{h=k\}}.
\]
In the expansion of the product of two correlations only identical unordered pairs of indices have nonzero expectation.

Each matrix has zero diagonal and at most two nonzero entries in each row. Consequently,
\[
 \|B_h\|_{\mathrm{op}}\le m_h^{-1/2},\quad
 \|B_h\|_{\mathrm F}^2=\tfrac12,\quad
 \max_i\sum_j B_h(i,j)^2\le(2m_h)^{-1}.
\]
Hence $\operatorname{tr}(B_h^4)\le \|B_h\|_{\mathrm{op}}^2\|B_h\|_{\mathrm F}^2\le(2m_h)^{-1}$. For the quadratic kernels indexed by $D_n$, the quantity $\Delta_n$ in Koike~\cite[Proposition 2.3(i)]{KoikeHD} is therefore $O(n^{-1/6})$: both the maximum square root of the fourth trace and the maximum influence square root times the Frobenius norm have this bound. Thus $(\log |D_n|)^5\Delta_n\to0$. The covariance matrix of the Gaussian comparison vector is exactly the identity, its minimum variance is one, and the input $\psi_1$ norms are uniformly bounded. Applying that proposition with independent standard normal variables $Z_h$ gives
\begin{equation}\label{eq:random-rectangle}
 \sup_R\left|\Pr((Q_h)_{h\in D_n}\in R)-
 \Pr((Z_h)_{h\in D_n}\in R)\right|\longrightarrow0,
\end{equation}
where $R$ ranges over axis-parallel rectangles. The thresholds may thus vary with the lag.

For the remaining lags, $|C_h|\le n^{1/3}\max_{j\le n}|X_j|^2$. The exponential moment assumption and a union bound give $\max_{j\le n}|X_j|=O_{\mathbb P}(\log n)$. Hence
\[
 \max_{h\notin D_n,\,1\le h<n}|C_h|=o_{\mathbb P}(\sqrt{n\log n}).
\]
At any fixed normalized height $x$, these lags exceed the threshold $\sqrt{2n(a_n+x)}$ with probability tending to zero.

\subsection{Gaussian tails and the location scale}
Put $L=\log n$, $y_h=Lh/n$, and $v=a_n+x$ for fixed $x\in\mathbb R$. In the Gaussian model the exceedance probability is
\[
 p_{h,n}(x)=\Pr\left(\frac{(1-h/n)Z_h^2}{2}>v\right)
 =2\overline\Phi\left(\sqrt{\frac{2v}{1-h/n}}\right),
\]
where $\overline\Phi$ is the standard normal upper tail. For every fixed $T>0$, uniformly for $y_h\le T$, the normal tail asymptotic gives
\begin{equation}\label{eq:random-tail}
 p_{h,n}(x)=(1+o(1))\frac{L}{n}\exp(-x-y_h).
\end{equation}
The tail is asymptotic to $\sqrt{1-h/n}\exp(-v/(1-h/n))/\sqrt{\pi v}$. In this range $v/(1-h/n)=v+y_h+o(1)$ and $e^{-v}/\sqrt{\pi v}\sim (L/n)e^{-x}$. The decrease in variance with lag confines the relevant exceedances to lags of order $n/\log n$. Together with the factor $v^{-1/2}$ in the normal tail, this accounts for the coefficient $3/2$ of the $\log\log n$ correction.

For all $1\le h<n$ and sufficiently large $n$, the normal tail bound, $v\ge L/2$, and $(1-h/n)^{-1}\ge1+h/n$ give $p_{h,n}(x)\le c_x(L/n)e^{-y_h/2}$. Summing~\eqref{eq:random-tail} as a Riemann sum with mesh $L/n$, using this bound to control the unbounded tail, yields for every fixed interval $I\subseteq[0,\infty)$
\begin{equation}\label{eq:random-intensity}
 \sum_{h\in D_n:\,y_h\in I}p_{h,n}(x)\longrightarrow e^{-x}w(I),
 \qquad w(I)=\int_I e^{-y}\,dy.
\end{equation}
The omitted lags cannot affect the Riemann sum on bounded intervals. The largest exceedance probability tends to zero, so the sum of squared probabilities on $D_n$ tends to zero.

\subsection{Joint convergence of the maximum and its location}
Partition $[0,\infty)$ into finitely many intervals $I_j$ of positive length, and let $U_{j,n}$ be the maximum of $C_h^2/(2n)-a_n$ over $y_h\in I_j$. For fixed thresholds $x_j$, the joint event $U_{j,n}\le x_j$ for all $j$ is a rectangle event for the normalized correlations in $D_n$, up to an error of probability $o(1)$ from the discarded lags. By~\eqref{eq:random-rectangle}, its probability differs by $o(1)$ from
\[
 \prod_j\prod_{h\in D_n:\,y_h\in I_j}(1-p_{h,n}(x_j)).
\]
Taking logarithms and using~\eqref{eq:random-intensity} and the vanishing sum of squared exceedance probabilities, we obtain
\begin{equation}\label{eq:random-blocks}
 \Pr(U_{j,n}\le x_j\text{ for all }j)\longrightarrow
 \exp\left(-\sum_j w(I_j)e^{-x_j}\right).
\end{equation}
For a single interval this is the Gumbel law for the maximum. To identify the maximizing lag, take $I_1=[0,t]$ and $I_2=(t,\infty)$ for fixed $t>0$. Their weights are $w=1-e^{-t}$ and $1-w=e^{-t}$. The limiting block maxima are independent with continuous distributions; in particular the probability of a tie across the two blocks tends to zero. The limiting probability that the first block wins and the overall maximum is at most $x$ is
\[
 \int_{-\infty}^x e^{-(1-w)e^{-s}}\,d(e^{-we^{-s}})
 =w\exp(-e^{-x}).
\]
This is the joint distribution function of the independent Gumbel and mean-one exponential variables in Theorem~\ref{thm:random-general}. The case $t=0$ follows from $H_n\ge1$. The argument is independent of the rule used to resolve ties, proving the theorem in the stated generality. Any median of $H_n$ is asymptotic to $(\log 2)n/\log n$, since the limiting location distribution is continuous and strictly increasing at its median.

\begin{remark}[Centered observations]\label{rem:random-centered}
The joint limit remains valid if each $X_j$ is replaced by $X_j-\bar X_n$, where $\bar X_n=n^{-1}\sum_{j=1}^n X_j$. Writing $S_k=\sum_{j=1}^kX_j$ and $S_0=0$, the change in the correlation at lag $h$ is
\[
 -\bar X_n(S_{n-h}+S_n-S_h)+(n-h)\bar X_n^2.
\]
Kolmogorov's maximal inequality gives $\max_{k\le n}|S_k|=O_{\mathbb P}(\sqrt n)$, so this change is uniformly $O_{\mathbb P}(1)$. Since $M_n=O_{\mathbb P}(\sqrt{n\log n})$, the normalized squared heights change uniformly by $o_{\mathbb P}(1)$. Hence the block convergence~\eqref{eq:random-blocks} and the argument comparing the two block maxima still apply. In particular, for the sample autocovariance $\hat\gamma_h=n^{-1}\sum_{j=1}^{n-h}(X_j-\bar X_n)(X_{j+h}-\bar X_n)$, the height coordinate is $n\max_{1\le h<n}|\hat\gamma_h|^2/2-a_n$.
\end{remark}

For independent uniform signs, Theorem~\ref{thm:random-extremes} gives $M_n/\sqrt{2n\log n}\to1$ in probability, in agreement with the first-order asymptotic. The typical PSL is therefore larger than the scale of the existence bound in Theorem~\ref{thm:main} by a factor of order $\sqrt{\log n}$.

\section{Concluding remarks}
The lower bounds in Sections~\ref{sec:local} and~\ref{sec:modulated-lower} concern the indicated structured families. Modulation periods growing with the field size are not covered. The uniform bound for all Galois sequences and the question on recursively constructed sequences in~\cite[Conjectures 3.4.8 and 3.4.4]{SchmidtSurvey} are not settled by these results.

Appendix~\ref{sec:finite} gives convergent finite bounds for $\kappa$; a closed form and attainment by a finite periodic phase assignment remain undetermined. For full-length Legendre sequences, the minimum PSL over rotations lies between orders $\sqrt p\log\log p$ and $\sqrt p\log p$. Its precise asymptotic order remains open.

\appendix
\section{Periodic approximation and a finite description of the endpoint}\label{sec:finite}
For an odd positive integer $d$, let $R_d$ denote the minimum essential oscillation of~\eqref{eq:periodic-phase} over admissible period-$d$ phases. This minimum exists because the admissible assignments form a compact finite-dimensional set and the endpoint formula~\eqref{eq:grid-endpoints} is continuous in the phases.
\begin{theorem}\label{thm:periodic-density}
As $r\to\infty$ through odd integers, $R_{2^r-1}\to\kappa$.
\end{theorem}
\begin{proof}
The lower bound $R_d\ge\kappa$ is immediate from Theorem~\ref{thm:variational}. For the upper bound take $d=2^r-1$, with $r\ge3$ odd, and choose random admissible periodic phases. Put $a_0=1$. Every doubling orbit has odd length dividing $r$ and no nonzero orbit meets its negative. Indeed, if $2^j k=-k\pmod d$, then the orbit length divides $2j$, hence divides $j$, which would imply $2k=0\pmod d$. Assign independent Haar phases to the orbit pairs, using conjugate values on opposite orbits.

The right endpoint values $v_l$ in~\eqref{eq:grid-endpoints} obey $v_l-v_{l-1}=c_{-l}-a_0/d$. After subtracting their discrete mean, they have the Fourier representation
\begin{equation}\label{eq:periodic-grid-fourier}
 v_l-\bar v=\sum_{0<|k|\le(d-1)/2}
 \frac{a_k e(kl/d)}{d(1-e(-k/d))}.
\end{equation}
Each coefficient has modulus at most $1/(4|k|)$. The left limits form the translate of the right endpoint set by $-a_0/d$, so the essential oscillation is the grid oscillation plus $1/d$.

For the low frequencies, doubling modulo $d$ is a cyclic rotation of the $r$ binary digits, and taking the negative is bitwise complementation. Distinct positive odd integers below $2^{\lfloor r/3\rfloor}$ belong to distinct orbit pairs. To see this, note that an odd integer has its lowest bit set, and rotating another set bit to the lowest position sends the original lowest bit to a position at least $r-\lfloor r/3\rfloor$, outside this range. Complementation has more than $r/2$ set bits, also outside the range. Consequently the phases of the low positive frequencies have exactly the same dependence by odd parts as the random Fourier model.

In an arbitrary positive dyadic band $[B,2B)$ restricted to $k\le(d-1)/2$, each orbit pair contributes at most $2r$ frequencies. Grouping by orbit pairs gives independent mean-zero groups, whose moduli at any fixed $x$ are bounded by $m_j/B$, where $m_j$ is the number of frequencies in the group. The fourth moment is bounded by a constant times
\[
 \left(\sum_j m_j^2/B^2\right)^2\ll r^2/B^2.
\]
The same bandwise Parseval and Cauchy--Schwarz argument as before bounds the expected sup norm by $O(r^{1/2}B^{-1/4})$. Summing the high bands $B\gtrsim2^{r/3}$ gives $O(r^{1/2}2^{-r/12})$. The bands entirely below the low-frequency threshold use instead the bound $O(B^{-1/4})$ from Lemma~\ref{lem:random-band}; the single band crossing the threshold can be included among the high bands. The negative frequencies are conjugates of the positive ones.

For any fixed finite cutoff, the coefficients in~\eqref{eq:periodic-grid-fourier} converge in distribution to the corresponding coefficients of $F$, and the grid becomes dense. The finite-frequency oscillation on the grid thus converges in distribution to its continuous counterpart. The above expected sup norm tail estimates, followed by the limit of the cutoff, show that the random periodic oscillation converges in distribution to $\operatorname{osc}F$. The additional $1/d$ from the left endpoints tends to zero. Since $\Pr(\operatorname{osc}F<\kappa+\varepsilon)>0$ for every $\varepsilon>0$, the open-set inequality gives $R_d<\kappa+\varepsilon$ for all sufficiently large odd $r$.
\end{proof}

For an integer $j\ge2$, set $D=2^{3j}$, $K=D^2$. For a vector of integers $p=(p_u)_{u<D,\ u\text{ odd}}$ with $0\le p_u<K$, define
\[
 B_p(x)=\frac1\pi\sum_{1\le k<D}\frac{1-k/D}{k}
 \sin\bigl(2\pi(p_{o(k)}/K+kx)\bigr),
\]
and put
\begin{equation}\label{eq:finite-formula}
 L_j=\min_p\left(\max_{t\in\{0,\ldots,K-1\}}B_p(t/K)-\min_{t\in\{0,\ldots,K-1\}}B_p(t/K)\right).
\end{equation}
\begin{theorem}\label{thm:finite-formula}
With
\[
 E_j=(L_j+4/D+2\cdot2^{-j})(1+2/j)+70\cdot2^{-j/6},
\]
one has
\begin{equation}\label{eq:finite-errors}
 L_j-\frac{2(1+\log D)}{K}\le\kappa\le E_j.
\end{equation}
The gap between the bounds is $O(1/j)$; in particular $\kappa=\lim_{j\to\infty}L_j$. Each $\pi L_j$ is algebraic.
\end{theorem}
\begin{proof}
Choose minimizing phases from Theorem~\ref{thm:variational} and take the Fej\'er mean $K_D*f_z$. Its oscillation is at most $\kappa$. Rounding the finitely many relevant phases to nearest $K$th roots of unity changes the polynomial in sup norm by at most $(1+\log D)/K$: the phase error is at most $\pi/K$ and the coefficient magnitudes sum to at most $(1+\log D)/\pi$. Restricting to a grid cannot increase oscillation. This proves the lower bound in~\eqref{eq:finite-errors}.

For the reverse inequality take a vector attaining $L_j$, extend its phases arbitrarily, and define $f_z$ in $L^2$. It need not be bounded. Its Fej\'er polynomial $P_D=K_D*f_z=B_p$ satisfies $\|P_D'\|_\infty\le2D$. Consequently the continuous oscillation $R$ of $P_D$ is at most $L_j+4/D$ (each endpoint may be approximated by a grid point). For the polynomials $Q_l=K_{2^l}*f_z$ used in the proof of Theorem~\ref{thm:variational}, comparing their Fourier coefficients gives
\[
 \|Q_l-K_{2^l}*P_D\|_\infty\le2^l/D\le2^{-j}
 \qquad(j-1\le l\le2j-1).
\]
All these $Q_l$ therefore take values in a common interval of length $R+2\cdot2^{-j}$. Apply the same multiscale construction with $J=L=j$; it yields $\operatorname{osc}T\le(R+2\cdot2^{-j})(1+2/j)$, using only this common range of the $Q_l$, not boundedness of the original $f_z$. Estimate~\eqref{eq:explicit-rounding} for restoring unit phases gives $\kappa\le E_j$. The lower bound already shows that $L_j$ is uniformly bounded, so the stated error gap follows. All sine values in~\eqref{eq:finite-formula} are algebraic because the arguments are rational multiples of $2\pi$, proving the last assertion.
\end{proof}

\section*{Declaration of competing interest}
The author declares no competing interests.

\section*{Funding}
This research did not receive any specific grant from funding agencies in the public, commercial, or not-for-profit sectors.

\section*{Data availability}
No external datasets were used in this theoretical study.

\section*{Code availability}
The Python script \texttt{verify\_period31.py}, which verifies the rational-arithmetic certificate for the period-31 phase construction, is provided as supplementary material. The script \texttt{make\_figures.py} reproduces the figures from the formulas and phase assignments in the paper.

\section*{Declaration of generative AI and AI-assisted technologies in the manuscript preparation process}
The author used ChatGPT (OpenAI) to explore proof strategies, including approaches to improving the asymptotic upper bound for arbitrary integer lengths, and to assist with proof review, translation from Japanese into English, and \LaTeX{} typesetting. The author independently verified all mathematical arguments in the final manuscript and takes full responsibility for its content.

\bibliographystyle{amsplain}
\bibliography{references}
\end{document}